\ExplSyntaxOn
\msg_new:nnn { tex-studies-arxiv } { xelatex-required }
{ This~arXiv~wrapper~requires~XeLaTeX.~Run~latexmk~-xelatex. }
\sys_if_engine_xetex:F
{ \msg_fatal:nn { tex-studies-arxiv } { xelatex-required } }
\ExplSyntaxOff
\documentclass[12pt, reqno]{amsart}
\makeatletter
\ExplSyntaxOn

\ExplSyntaxOff

\def\part{\@startsection{part}{0}%
  \z@{\linespacing\@plus\linespacing}{.5\linespacing}%
  {\normalfont\bfseries\centering}}
\def\yj@part{part}
\def\@seccntformat#1{%
  \expandafter\ifx\csname yj@#1\endcsname\yj@part
    \csname the#1\endcsname\@secnumpunct
  \else
    \protect\textup{\protect\@secnumfont
      \csname the#1\endcsname
      \protect\@secnumpunct
    }%
  \fi
}
\ExplSyntaxOn

\keys_define:nn { yj-bib }
  {}

\usepackage[
  backend=biber,
  datamodel=yj-amsalpha,
  backref=true,
  bibstyle=alphabetic,
  citestyle=yj-amsalpha,
  isbn=false,
  doi=false,
  url=false,
  giveninits=true,
  maxnames=4,
  minnames=4,
  date=year,
  labeldate=year
]{biblatex}
\usepackage{biblatex-shortfields}
\newtoggle{bbx:mr}
\DeclareBibliographyOption[boolean]{mr}[true]{\settoggle{bbx:mr}{#1}}

\DeclareLabelalphaTemplate{
  \labelelement{
    \field[final]{shorthand}
    \field{label}
    \field[strwidth=3,strside=left,ifnames=1]{labelname}
    \field[strwidth=1,strside=left]{labelname}
  }
  \labelelement{
    \field[strwidth=2,strside=right]{year}
    \literal{nd}
  }
}
\tl_new:N \l__yjamsalpha_label_tl
\DeclareFieldFormat{labelalpha}{%
  \ifboolexpr{
    test {\iffieldundef{year}}
    and
    test {\iffieldundef{shorthand}}
  }
    {\savefield{labelalpha}{\l__yjamsalpha_label_tl}%
     \exp_args:NV \tl_range:nnn \l__yjamsalpha_label_tl {1}{-3}}
    {#1}}
\DeclareSortingTemplate{yjamsalpha}{
  \sort{\field{presort}}
  \sort[final]{\field{sortkey}}
  \sort{
    \field{shorthand}
    \field[strwidth=-2,strside=left]{labelalpha}
  }
  \sort{
    \field{sortyear}
    \field{year}
    \literal{0000}
  }
  \sort{
    \field{sortname}
    \field{author}
    \field{editor}
    \field{translator}
    \field{sorttitle}
    \field{title}
  }
  \sort{
    \field{sortyear}
    \field{year}
  }
  \sort{
    \field{sorttitle}
    \field{title}
  }
  \sort{
    \field{volume}
    \literal{0}
  }
}
\renewcommand*{\subtitlepunct}{\addcolon\space}
\DeclareFieldFormat{yjams:titlecase}{\MakeSentenceCase*{#1}}
\DeclareFieldFormat{journaltitle}{#1\isdot}
\DeclareFieldFormat{booktitle}{#1}
\DeclareFieldFormat[article,periodical]{volume}{\mkbibbold{#1}}
\DeclareFieldFormat[article,periodical]{pages}{#1}

\DeclareFieldFormat{eprint:arxiv}{%
  arXiv\addcolon\space
  \ifhyperref
    {\hyper@linkurl{%
       \nolinkurl{#1}%
       \iffieldundef{eprintclass}
         {}
         {\addspace\texttt{\mkbibbrackets{\thefield{eprintclass}}}}}%
       {https://arxiv.org/\abx@arxivpath/#1}}
    {\nolinkurl{#1}%
     \iffieldundef{eprintclass}
       {}
       {\addspace\texttt{\mkbibbrackets{\thefield{eprintclass}}}}}}
\DeclareFieldAlias{eprint:arXiv}{eprint:arxiv}

\newcommand*{\yjams@ifstandalonepreprint}{%
  \ifboolexpr{
    not test {\iffieldundef{eprint}}
    and
    (test {\iffieldequalstr{eprinttype}{arxiv}}
     or test {\iffieldequalstr{eprinttype}{arXiv}}
     or test {\iffieldequalstr{eprinttype}{hexagon}}
     or test {\iffieldequalstr{eprinttype}{Hexagon}})
    and
    (test {\ifentrytype{online}}
     or test {\ifentrytype{misc}}
     or (test {\ifentrytype{article}}
         and test {\iffieldundef{journaltitle}}
         and test {\iffieldundef{journalsubtitle}}
         and test {\iffieldundef{journaltitleaddon}}
         and test {\iffieldundef{shortjournal}}
         and test {\iffieldundef{issn}}
         and test {\iffieldundef{volume}}
         and test {\iffieldundef{number}}
         and test {\iffieldundef{eid}}))}}

\renewbibmacro*{date}{%
  \yjams@ifstandalonepreprint
    {\iftoggle{bbx:eprint}
       {\usebibmacro{eprint}%
        \newunit}
       {}}
    {}%
  \printdate}

\letbibmacro{yjams:doi+eprint+url}{doi+eprint+url}
\renewbibmacro*{doi+eprint+url}{%
  \yjams@ifstandalonepreprint
    {\begingroup
     \togglefalse{bbx:eprint}%
     \usebibmacro{yjams:doi+eprint+url}%
     \endgroup}
    {\usebibmacro{yjams:doi+eprint+url}}}

\DeclareFieldFormat{eprint:hexagon}{%
  hexagon\addcolon\space
  \ifhyperref
    {\hyper@linkurl{%
       \nolinkurl{#1}%
       \iffieldundef{eprintclass}
         {}
         {\addspace\texttt{\mkbibbrackets{\thefield{eprintclass}}}}}%
       {https://hexagonmath.org/#1}}
    {\nolinkurl{#1}%
     \iffieldundef{eprintclass}
       {}
       {\addspace\texttt{\mkbibbrackets{\thefield{eprintclass}}}}}}
\DeclareFieldAlias{eprint:Hexagon}{eprint:hexagon}

\DeclareFieldFormat
  [article,periodical,book,mvbook,inbook,bookinbook,suppbook,
   collection,mvcollection,incollection,suppcollection,
   proceedings,mvproceedings,inproceedings,
   reference,mvreference,inreference]
  {number}{\bibstring{number}\addnbspace #1}

\DeclareFieldFormat
  [article,inbook,incollection,inproceedings,patent,thesis,unpublished]
  {title}{\mkbibemph{#1}}

\AtBeginBibliography{\sloppy}

\renewbibmacro*{name:given-family}[4]{%
  \usebibmacro{name:delim}{#2#3#1}%
  \usebibmacro{name:hook}{#2#3#1}%
  \mkbibcompletenamegivenfamily{%
    \ifdefvoid{#2}
      {}
      {\mkbibnamegiven{#2}\isdot\bibnamedelimd}%
    \ifdefvoid{#3}
      {}
      {\mkbibnameprefix{#3}\isdot
       \ifprefchar
         {}
         {\ifuseprefix{\bibnamedelimc}{\bibnamedelimd}}}%
    \mkbibnamefamily{#1}\isdot
    \ifdefvoid{#4}{}{\addcomma\bibnamedelimd\mkbibnamesuffix{#4}\isdot}}}

\newbibmacro*{yjams:editor+others}{%
  \ifboolexpr{
    test \ifuseeditor
    and
    not test {\ifnameundef{editor}}
  }
    {\printnames{editor}%
     \setunit{\addspace}%
     \printtext[parens]{\usebibmacro{editor+othersstrg}}%
     \clearname{editor}}
    {}}
\renewbibmacro*{editor+others}{\usebibmacro{yjams:editor+others}}

\newbibmacro*{yjams:language}{%
  \iflistundef{language}
    {}
    {\setunit{\addspace}%
     \printtext[parens]{\printlist{language}}}}

\renewbibmacro*{in:}{}

\renewbibmacro*{title}{%
  \ifboolexpr{
    test {\iffieldundef{title}}
    and
    test {\iffieldundef{subtitle}}
  }
    {}
    {\printtext[title]{%
       \printfield[yjams:titlecase]{title}%
       \setunit{\subtitlepunct}%
       \printfield[yjams:titlecase]{subtitle}}%
     \newunit}%
  \printfield{titleaddon}}

\renewbibmacro*{maintitle}{%
  \ifboolexpr{
    test {\iffieldundef{maintitle}}
    and
    test {\iffieldundef{mainsubtitle}}
  }
    {}
    {\printtext[maintitle]{%
       \printfield[yjams:titlecase]{maintitle}%
       \setunit{\subtitlepunct}%
       \printfield[yjams:titlecase]{mainsubtitle}}%
     \newunit}%
  \printfield{maintitleaddon}}

\renewbibmacro*{series+number}{%
  \iffieldundef{shortseries}
    {\printfield[noformat]{series}}
    {\printfield[noformat]{shortseries}}%
  \setunit*{\addcomma\space}%
  \printfield{number}%
  \newunit}

\renewbibmacro*{maintitle+title}{%
  \iffieldsequal{maintitle}{title}
    {\clearfield{maintitle}%
     \clearfield{mainsubtitle}%
     \clearfield{maintitleaddon}}
    {\iffieldundef{maintitle}
       {}
       {\usebibmacro{maintitle}%
        \newunit\newblock
        \iffieldundef{volume}
          {}
          {\printfield{volume}%
           \printfield{part}%
           \setunit{\subtitlepunct}}}}%
  \usebibmacro{title}%
  \newunit}

\renewbibmacro*{maintitle+booktitle}{%
  \iffieldundef{maintitle}
    {}
    {\usebibmacro{maintitle}%
     \newunit\newblock
     \iffieldundef{volume}
       {}
       {\printfield{volume}%
        \printfield{part}%
        \setunit{\subtitlepunct}}}%
  \usebibmacro{booktitle}%
  \newunit}

\renewbibmacro*{journal+issuetitle}{%
  \usebibmacro{journal}%
  \setunit*{\addspace}%
  \printfield{volume}%
  \yjams@ifstandalonepreprint
    {\newunit\usebibmacro{date}}
    {\setunit{\addspace}%
     \iffieldundef{year}
       {}
       {\printtext[parens]{\printfield{year}}}}%
  \newunit
  \printfield{number}%
  \setunit{\bibeidpunct}%
  \printfield{eid}%
  \ifboolexpr{
    test {\ifentrytype{article}}
    and
    not test {\iffieldundef{eid}}
    and
    test {\iffieldundef{pages}}
  }
    {\setunit*{\addcomma\space}%
     \printfield{pagetotal}}
    {}%
  \newunit}

\renewbibmacro*{note+pages}{%
  \ifentrytype{article}
    {\printfield{pages}%
     \usebibmacro{yjams:language}%
     \newunit
     \printfield{note}}
    {\printfield{note}%
     \setunit{\bibpagespunct}%
     \printfield{pages}}%
  \newunit}

\newbibmacro*{yjams:publisher+location}{%
  \printlist{publisher}%
  \setunit*{\addcomma\space}%
  \printlist{location}%
  \newunit}

\renewbibmacro*{publisher+location+date}{%
  \usebibmacro{yjams:publisher+location}%
  \usebibmacro{date}%
  \newunit}

\renewbibmacro*{institution+location+date}{%
  \printlist{institution}%
  \setunit*{\addcomma\space}%
  \printlist{location}%
  \setunit*{\addcomma\space}%
  \usebibmacro{date}%
  \newunit}

\newbibmacro*{yjams:container}{%
  \usebibmacro{maintitle+booktitle}%
  \ifboolexpr{
    test {\iffieldundef{venue}}
    and
    test {\iffieldundef{eventyear}}
  }
    {}
    {\setunit{\addspace}%
     \printtext[parens]{%
       \printfield{venue}%
       \setunit*{\addcomma\space}%
       \printeventdate}}%
  \ifnameundef{editor}
    {}
    {\setunit{\addspace}%
     \printtext[parens]{%
       \printnames{editor}%
       \setunit{\printdelim{editortypedelim}}%
       \usebibmacro{editorstrg}}}%
  \newunit}

\DeclareFieldFormat{mrnumber}{%
  \ifhyperref
    {\hyper@linkurl{MR\addnbspace #1}{https://mathscinet.ams.org/mathscinet-getitem?mr=#1}}
    {MR\addnbspace #1}}
\DeclareDataInheritance{*}{*}{\noinherit{mrnumber}}

\renewbibmacro*{addendum+pubstate}{%
  \printfield{addendum}%
  \newunit\newblock
  \printfield{pubstate}%
  \ifboolexpr{
    not togl {bbx:mr}
    or test {\iffieldundef{mrnumber}}
  }
    {}
    {\yjams@ifstandalonepreprint
       {}
       {\setunit{\addperiod\space}%
        \printfield{mrnumber}%
        \ifboolexpr{
          test {\iflistundef{pageref}}
          and (not togl {bbx:related} or test {\iffieldundef{related}})
        }
          {\nopunct}
          {}}}}

\newbibmacro*{yjams:finentry}{%
  \usebibmacro{doi+eprint+url}%
  \newunit\newblock
  \usebibmacro{addendum+pubstate}%
  \setunit{\bibpagerefpunct}\newblock
  \usebibmacro{pageref}%
  \newunit\newblock
  \iftoggle{bbx:related}
    {\usebibmacro{related:init}%
     \usebibmacro{related}}
    {}%
  \usebibmacro{finentry}}

\DeclareBibliographyDriver{article}{%
  \usebibmacro{bibindex}%
  \usebibmacro{begentry}%
  \usebibmacro{author/translator+others}%
  \setunit{\printdelim{nametitledelim}}\newblock
  \usebibmacro{title}%
  \newunit
  \ifentrytype{article}
    {}
    {\printlist{language}}%
  \newunit\newblock
  \usebibmacro{byauthor}%
  \newunit\newblock
  \usebibmacro{bytranslator+others}%
  \newunit\newblock
  \printfield{version}%
  \newunit\newblock
  \usebibmacro{in:}%
  \usebibmacro{journal+issuetitle}%
  \newunit
  \usebibmacro{byeditor+others}%
  \newunit
  \usebibmacro{note+pages}%
  \newunit\newblock
  \iftoggle{bbx:isbn}
    {\printfield{issn}}
    {}%
  \newunit\newblock
  \usebibmacro{yjams:finentry}}

\DeclareBibliographyDriver{book}{%
  \usebibmacro{bibindex}%
  \usebibmacro{begentry}%
  \usebibmacro{author/editor+others/translator+others}%
  \setunit{\printdelim{nametitledelim}}\newblock
  \usebibmacro{maintitle+title}%
  \newunit
  \usebibmacro{byauthor}%
  \newunit\newblock
  \usebibmacro{byeditor+others}%
  \newunit\newblock
  \printfield{edition}%
  \newunit
  \iffieldundef{maintitle}
    {\printfield{volume}%
     \printfield{part}}
    {}%
  \newunit
  \printfield{volumes}%
  \newunit\newblock
  \usebibmacro{series+number}%
  \newunit\newblock
  \usebibmacro{chapter+pages}%
  \newunit\newblock
  \usebibmacro{publisher+location+date}%
  \usebibmacro{yjams:language}%
  \newunit
  \printfield{note}%
  \newunit\newblock
  \usebibmacro{yjams:finentry}}

\DeclareBibliographyDriver{collection}{%
  \usebibmacro{bibindex}%
  \usebibmacro{begentry}%
  \usebibmacro{editor+others}%
  \setunit{\printdelim{nametitledelim}}\newblock
  \usebibmacro{maintitle+title}%
  \newunit
  \usebibmacro{byauthor}%
  \newunit\newblock
  \usebibmacro{byeditor+others}%
  \newunit\newblock
  \printfield{edition}%
  \newunit
  \iffieldundef{maintitle}
    {\printfield{volume}%
     \printfield{part}}
    {}%
  \newunit
  \printfield{volumes}%
  \newunit\newblock
  \usebibmacro{series+number}%
  \newunit\newblock
  \usebibmacro{chapter+pages}%
  \newunit\newblock
  \usebibmacro{publisher+location+date}%
  \usebibmacro{yjams:language}%
  \newunit
  \printfield{note}%
  \newunit
  \printfield{pagetotal}%
  \newunit\newblock
  \iftoggle{bbx:isbn}
    {\printfield{isbn}}
    {}%
  \newunit\newblock
  \usebibmacro{yjams:finentry}}

\DeclareBibliographyDriver{incollection}{%
  \usebibmacro{bibindex}%
  \usebibmacro{begentry}%
  \usebibmacro{author/translator+others}%
  \setunit{\printdelim{nametitledelim}}\newblock
  \usebibmacro{title}%
  \newunit\newblock
  \usebibmacro{yjams:container}%
  \newunit
  \iffieldundef{maintitle}
    {\printfield{volume}%
     \printfield{part}}
    {}%
  \newunit\newblock
  \usebibmacro{series+number}%
  \newunit\newblock
  \usebibmacro{yjams:publisher+location}%
  \printfield{edition}%
  \newunit
  \usebibmacro{date}%
  \newunit
  \printfield{note}%
  \newunit\newblock
  \usebibmacro{chapter+pages}%
  \usebibmacro{yjams:language}%
  \newunit\newblock
  \usebibmacro{yjams:finentry}}

\DeclareBibliographyDriver{inproceedings}{%
  \usebibmacro{bibindex}%
  \usebibmacro{begentry}%
  \usebibmacro{author/translator+others}%
  \setunit{\printdelim{nametitledelim}}\newblock
  \usebibmacro{title}%
  \newunit\newblock
  \usebibmacro{yjams:container}%
  \newunit
  \iffieldundef{maintitle}
    {\printfield{volume}%
     \printfield{part}}
    {}%
  \newunit\newblock
  \usebibmacro{series+number}%
  \newunit\newblock
  \printlist{organization}%
  \newunit
  \usebibmacro{publisher+location+date}%
  \newunit\newblock
  \printfield{note}%
  \newunit\newblock
  \usebibmacro{chapter+pages}%
  \usebibmacro{yjams:language}%
  \newunit\newblock
  \usebibmacro{yjams:finentry}}

\DeclareBibliographyDriver{booklet}{%
  \usebibmacro{bibindex}%
  \usebibmacro{begentry}%
  \usebibmacro{author/editor+others/translator+others}%
  \setunit{\printdelim{nametitledelim}}\newblock
  \usebibmacro{title}%
  \newunit
  \printlist{language}%
  \newunit\newblock
  \usebibmacro{byauthor}%
  \newunit\newblock
  \usebibmacro{byeditor+others}%
  \newunit\newblock
  \printfield{howpublished}%
  \newunit\newblock
  \printfield{type}%
  \newunit\newblock
  \usebibmacro{location+date}%
  \newunit
  \printfield{note}%
  \newunit\newblock
  \usebibmacro{chapter+pages}%
  \newunit
  \printfield{pagetotal}%
  \newunit\newblock
  \iftoggle{bbx:isbn}
    {\printfield{isbn}}
    {}%
  \newunit\newblock
  \usebibmacro{yjams:finentry}}

\bool_new:N \l__yjams_organization_heading_bool

\DeclareBibliographyDriver{manual}{%
  \usebibmacro{bibindex}%
  \usebibmacro{begentry}%
  \bool_set_false:N \l__yjams_organization_heading_bool
  \ifboolexpr{
    test {\ifnameundef{author}}
    and
    test {\ifnameundef{editor}}
    and
    not test {\iflistundef{organization}}
  }
    {\bool_set_true:N \l__yjams_organization_heading_bool
     \printlist{organization}%
     \setunit*{\addcomma\space}%
     \printlist{location}}
    {\usebibmacro{author/editor}}%
  \setunit{\printdelim{nametitledelim}}\newblock
  \usebibmacro{title}%
  \newunit
  \printlist{language}%
  \newunit\newblock
  \usebibmacro{byauthor}%
  \newunit\newblock
  \usebibmacro{byeditor}%
  \newunit\newblock
  \bool_if:NF \l__yjams_organization_heading_bool
    {\printlist{organization}%
     \newunit
     \printlist{location}%
     \newunit}%
  \printfield{edition}%
  \newunit\newblock
  \usebibmacro{series+number}%
  \newunit\newblock
  \printfield{type}%
  \newunit
  \printfield{version}%
  \newunit\newblock
  \printlist{publisher}%
  \newunit
  \usebibmacro{date}%
  \newunit
  \printfield{note}%
  \newunit\newblock
  \usebibmacro{chapter+pages}%
  \newunit
  \printfield{pagetotal}%
  \newunit\newblock
  \iftoggle{bbx:isbn}
    {\printfield{isbn}}
    {}%
  \newunit\newblock
  \usebibmacro{yjams:finentry}}

\DeclareBibliographyDriver{misc}{%
  \usebibmacro{bibindex}%
  \usebibmacro{begentry}%
  \usebibmacro{author/editor+others/translator+others}%
  \setunit{\printdelim{nametitledelim}}\newblock
  \usebibmacro{title}%
  \newunit
  \printlist{language}%
  \newunit\newblock
  \usebibmacro{byauthor}%
  \newunit\newblock
  \usebibmacro{byeditor+others}%
  \newunit\newblock
  \printfield{howpublished}%
  \newunit\newblock
  \printfield{type}%
  \newunit
  \printfield{version}%
  \newunit\newblock
  \usebibmacro{organization+location+date}%
  \newunit
  \printfield{note}%
  \newunit\newblock
  \usebibmacro{yjams:finentry}}

\DeclareBibliographyDriver{proceedings}{%
  \usebibmacro{bibindex}%
  \usebibmacro{begentry}%
  \bool_set_false:N \l__yjams_organization_heading_bool
  \ifnameundef{editor}
    {\bool_set_true:N \l__yjams_organization_heading_bool
     \printlist{organization}}
    {\usebibmacro{yjams:editor+others}}%
  \setunit{\printdelim{nametitledelim}}\newblock
  \usebibmacro{maintitle+title}%
  \newunit
  \printlist{language}%
  \newunit\newblock
  \usebibmacro{event+venue+date}%
  \newunit\newblock
  \usebibmacro{byeditor+others}%
  \newunit\newblock
  \iffieldundef{maintitle}
    {\printfield{volume}%
     \printfield{part}}
    {}%
  \newunit
  \printfield{volumes}%
  \newunit\newblock
  \usebibmacro{series+number}%
  \newunit\newblock
  \printlist{location}%
  \newunit
  \bool_if:NF \l__yjams_organization_heading_bool
    {\printlist{organization}%
     \newunit}%
  \printlist{publisher}%
  \newunit
  \usebibmacro{date}%
  \newunit
  \printfield{note}%
  \newunit\newblock
  \usebibmacro{chapter+pages}%
  \newunit
  \printfield{pagetotal}%
  \newunit\newblock
  \iftoggle{bbx:isbn}
    {\printfield{isbn}}
    {}%
  \newunit\newblock
  \usebibmacro{yjams:finentry}}

\DeclareBibliographyDriver{report}{%
  \usebibmacro{bibindex}%
  \usebibmacro{begentry}%
  \usebibmacro{author}%
  \setunit{\printdelim{nametitledelim}}\newblock
  \usebibmacro{title}%
  \newunit
  \printlist{language}%
  \newunit\newblock
  \usebibmacro{byauthor}%
  \newunit\newblock
  \printfield{type}%
  \setunit*{\addspace}%
  \printfield{number}%
  \newunit\newblock
  \printfield{version}%
  \newunit\newblock
  \usebibmacro{institution+location+date}%
  \newunit
  \printfield{note}%
  \newunit\newblock
  \usebibmacro{chapter+pages}%
  \newunit
  \printfield{pagetotal}%
  \newunit\newblock
  \iftoggle{bbx:isbn}
    {\printfield{isrn}}
    {}%
  \newunit\newblock
  \usebibmacro{yjams:finentry}}

\DeclareBibliographyDriver{thesis}{%
  \usebibmacro{bibindex}%
  \usebibmacro{begentry}%
  \usebibmacro{author}%
  \setunit{\printdelim{nametitledelim}}\newblock
  \usebibmacro{title}%
  \newunit
  \printlist{language}%
  \newunit\newblock
  \usebibmacro{byauthor}%
  \newunit\newblock
  \printfield{type}%
  \newunit
  \usebibmacro{institution+location+date}%
  \newunit
  \printfield{note}%
  \newunit\newblock
  \usebibmacro{chapter+pages}%
  \newunit
  \printfield{pagetotal}%
  \newunit\newblock
  \iftoggle{bbx:isbn}
    {\printfield{isbn}}
    {}%
  \newunit\newblock
  \usebibmacro{yjams:finentry}}

\DeclareBibliographyAlias{conference}{inproceedings}
\renewcommand*{\bibpagerefpunct}{\addperiod\space}
\renewbibmacro*{pageref}{%
  \iflistundef{pageref}
    {}
    {\printtext{%
       {\footnotesize
        \printlist[pageref][-\value{listtotal}]{pageref}}}%
     \nopunct}}

\renewcommand{\mkbibbrackets}[1]{\textup{[#1]}}
\renewcommand*{\yjamsalpha@bracketbreak}{]\addcomma\space[}

\PassOptionsToPackage{dvipsnames}{xcolor}

\usepackage{pgfplots}
\pgfplotsset{compat=1.17}
\usepackage{quiver}
\ExplSyntaxOff
\usetikzlibrary{babel,calc,positioning,arrows.meta,intersections}
\ExplSyntaxOn
\usepackage{amsmath}
\usepackage{mathtools}
\ior_new:N \l__yj_math_eqnlines_ior
\file_if_exist:nT {eqnlines.sty}
{
  \ior_open:Nn \l__yj_math_eqnlines_ior {eqnlines.sty}
  \ior_str_map_inline:Nn \l__yj_math_eqnlines_ior
  {
    \regex_extract_once:nnNT
    { \A \s* \\ProvidesPackage \s* \{eqnlines\} \s* \x{5B} (\d{4}) [-/] (\d{2}) [-/] (\d{2}) }
    {#1} \l_tmpa_seq
    {
      \int_compare:nNnT
      { \seq_item:Nn \l_tmpa_seq {2} \seq_item:Nn \l_tmpa_seq {3} \seq_item:Nn \l_tmpa_seq {4} }
      > {20260127}
      { \PassOptionsToPackage{matrix=false}{eqnlines} }
      \ior_map_break:
    }
  }
  \ior_close:N \l__yj_math_eqnlines_ior
}
\usepackage[
  defaults=classic,
  env=none,
  ang=false,
  eqref=false
]{eqnlines}
\allowdisplaybreaks
\usepackage{amssymb}
\usepackage{stmaryrd}
\SetSymbolFont{stmry}{bold}{U}{stmry}{m}{n}
\usepackage{dsfont}

\DeclareMathOperator{\rmRe}{Re}
\DeclareMathOperator{\rmIm}{Im}

\RenewDocumentCommand{\pmod}{m}
  { \allowbreak \mkern4mu ({\operator@font mod}\mkern6mu #1) }

\clist_map_inline:nn
{
  supp, id, Id, rank, End, Aut, im, sgn, Hom, Ob, Pow, nullity, Gal, Irr,
  Coh, Per,
  Alt, Tr, GL, Sym, Spec, coker, SO, Gr, SU, Rad, Map, Res, Ind, Cl, FS,
  Bij, SL, Frac, Li, Ai, Log, ind, sech, csch, disc, Sp, arsinh, artanh,
  lcm, Ann, Ker, Sub, dist, Int,
  colim, vol, Coker, tr,
  dom, ran, cl, sign, Ad, DT
}
{ \exp_args:Nc \DeclareMathOperator {#1} {#1} }

\cs_new_nopar:Npn \__yj_math_middle: { \middle }
\cs_new_protected:Npn \__yj_middle_bar:nn #1#2
{
  \cs_if_eq:NNTF \delimsize \__yj_math_middle:
    { \mathpalette \__yj_auto_middle_bar:nn { {#1}{#2} } }
    { \mathrel { \delimsize\vert } }
}
\cs_new_protected:Npn \__yj_auto_middle_bar:nn #1#2
  { \__yj_auto_middle_bar_aux:nnn {#1} #2 }
\cs_new_protected:Npn \__yj_auto_middle_bar_aux:nnn #1#2#3
{
  \hbox_set:Nn \l_tmpa_box { $\m@th#1#2#3$ }
  \hbox_set:Nn \l_tmpb_box { $\m@th#1\vcenter{\hbox{}}$ }
  \dim_set:Nn \l_tmpa_dim
    { \box_ht:N \l_tmpa_box - \box_ht:N \l_tmpb_box }
  \dim_set:Nn \l_tmpb_dim
    { \box_dp:N \l_tmpa_box + \box_ht:N \l_tmpb_box }
  \dim_compare:nNnT { \l_tmpa_dim } < { \l_tmpb_dim }
    { \dim_set_eq:NN \l_tmpa_dim \l_tmpb_dim }
  \dim_set:Nn \l_tmpb_dim
    { \l_tmpa_dim * \delimiterfactor / 500 }
  \dim_set:Nn \l_tmpa_dim
    { 2 \l_tmpa_dim - \delimitershortfall }
  \dim_compare:nNnT { \l_tmpb_dim } < { \l_tmpa_dim }
    { \dim_set_eq:NN \l_tmpb_dim \l_tmpa_dim }
  \hbox_set:Nn \l_tmpa_box { $\m@th#1\vert$ }
  \dim_set:Nn \l_tmpa_dim
    { \box_ht:N \l_tmpa_box + \box_dp:N \l_tmpa_box }
  \dim_compare:nNnTF { \l_tmpb_dim } > { \l_tmpa_dim }
    {
      \mathrel
        {
          \smash
            {
              \vcenter
                {
                  \hbox
                    {
                      \vrule
                        width \fontdimen 8 \textfont 3
                        height \l_tmpb_dim
                    }
                }
            }
        }
    }
    { \mathrel { \vert } }
}
\DeclarePairedDelimiterX\setc[2]{\{}{\}}{
  \,#1 \__yj_middle_bar:nn {#1}{#2} #2\,
}
\DeclarePairedDelimiterX\vargs[2]{(}{)}{
  #1 \__yj_middle_bar:nn {#1}{#2} #2
}
\DeclarePairedDelimiter{\abs}{\lvert}{\rvert}

\DeclarePairedDelimiter{\angbr}{\langle}{\rangle}
\DeclarePairedDelimiterX{\angvargs}[2]{\langle}{\rangle}{
  #1 \__yj_middle_bar:nn {#1}{#2} #2
}

\NewDocumentCommand{\cdbr}{m}{\mathopen{[\![}#1\mathclose{]\!]}}

\NewDocumentCommand{\dd}{}{\mathop{}\!d}

\usepackage{centernot}
\NewDocumentCommand{\ndiv}{O{}}{\mathrel{\centernot{#1\vert}}}

\usepackage{mleftright}

\cs_new_protected:Nn \__yj_math_cycle:nn
{
  \seq_set_split:Nnn \l_tmpa_seq { , } {#2}
  (
    \int_zero:N \l_tmpa_int
    \seq_map_inline:Nn \l_tmpa_seq
    {
      \int_incr:N \l_tmpa_int
      \int_compare:nNnF { \l_tmpa_int } = { 1 } {#1}
      ##1
    }
  )
}

\NewDocumentCommand{\cycle}{O{\;} m}
{ \__yj_math_cycle:nn {#1} {#2} }
\usepackage{newtxtext}
\defaultfontfeatures{}

\usepackage[varvw]{newtxmath}
\usepackage{anyfontsize}

\DeclareSymbolFont{largesymbolsCM}{OMX}{cmex}{m}{n}

\let\sum\relax
\DeclareMathSymbol{\sum}{\mathop}{largesymbolsCM}{"50}

\let\prod\relax
\DeclareMathSymbol{\prod}{\mathop}{largesymbolsCM}{"51}

\let\coprod\relax
\DeclareMathSymbol{\coprod}{\mathop}{largesymbolsCM}{"60}

\let\rtimes\relax
\DeclareMathSymbol{\rtimes}{\mathbin}{AMSb}{"6F}

\usepackage[cal=cm, bb=ams]{mathalfa}
\DeclareMathAlphabet{\eulerScr}{U}{eus}{m}{n}
\usepackage{array}
\usepackage{booktabs}
\usepackage{longtable}
\usepackage{tabularx}
\usepackage{float}

\IfPackageLoadedF{hyperref}
  { \PassOptionsToPackage{pdfusetitle}{hyperref} }
\usepackage{xr-hyper}
\usepackage{hyperref}
\tl_const:Nn \c__yjrefs_shade_tl { 85 }
\hypersetup{
  linkcolor  = YellowOrange!\c__yjrefs_shade_tl!black,
  citecolor  = Aquamarine!\c__yjrefs_shade_tl!black,
  urlcolor   = violet!\c__yjrefs_shade_tl!black,
  colorlinks = true,
}

\tl_new:N \g__yjrefs_pdf_title_source_tl
\tl_new:N \g__yjrefs_pdf_author_source_tl
\tl_new:N \l__yjrefs_pdf_title_tl
\tl_new:N \l__yjrefs_pdf_author_tl
\bool_new:N \g__yjrefs_custom_pdf_metadata_bool

\cs_new_protected:Npn \yjrefs_set_pdf_metadata_sources:nn #1#2
  {
    \tl_gset:Nn \g__yjrefs_pdf_title_source_tl { #1 }
    \tl_gset:Nn \g__yjrefs_pdf_author_source_tl { #2 }
    \bool_gset_true:N \g__yjrefs_custom_pdf_metadata_bool
  }

\cs_new_protected:Npn \__yjrefs_apply_pdf_metadata:
  {
    \bool_if:NT \g__yjrefs_custom_pdf_metadata_bool
      {
        \exp_args:NNV \tl_set:No
          \l__yjrefs_pdf_title_tl \g__yjrefs_pdf_title_source_tl
        \exp_args:NNV \tl_set:No
          \l__yjrefs_pdf_author_tl \g__yjrefs_pdf_author_source_tl
        \tl_remove_all:Nn \l__yjrefs_pdf_title_tl { $ }
        \tl_remove_all:Nn \l__yjrefs_pdf_author_tl { $ }
        \tl_if_empty:NT \@pdftitle
          {
            \hypersetup
              { pdftitle = { \tl_use:N \l__yjrefs_pdf_title_tl } }
          }
        \tl_if_empty:NT \@pdfauthor
          {
            \hypersetup
              { pdfauthor = { \tl_use:N \l__yjrefs_pdf_author_tl } }
          }
      }
  }

\AddToHook{begindocument/before}{\__yjrefs_apply_pdf_metadata:}

\usepackage{zref-clever}
\zcsetup{cap, nameinlink=tsingle, noabbrev}
\usepackage{bookmark}
\usepackage{xurl}

\DeclareUrlCommand\grantnumber{\urlstyle{same}}
\bool_new:N \g__yjthm_noparent_bool

\keys_define:nn { yj-theorems }
  {noparent .bool_gset:N = \g__yjthm_noparent_bool,
noparent .default:n   = true,
}

\usepackage{zref-clever}
\usepackage{keytheorems}

    \theoremstyle{plain}
    \bool_if:NTF \g__yjthm_noparent_bool
      { \newkeytheorem{theorem} }
      { \newkeytheorem{theorem}[parent=section] }
    \newkeytheorem{corollary}[sibling=theorem]
    \newkeytheorem{conjecture}[
      sibling=theorem,
      refname={conjecture,conjectures},
      Refname={Conjecture,Conjectures}
    ]
    \newkeytheorem{hypothesis}[
      sibling=theorem,
      refname={hypothesis,hypotheses},
      Refname={Hypothesis,Hypotheses}
    ]
    \newkeytheorem{lemma}[sibling=theorem]
    \newkeytheorem{property}[
      sibling=theorem,
      refname={property,properties},
      Refname={Property,Properties}
    ]
    \newkeytheorem{proposition}[sibling=theorem]
    \newkeytheorem{proposition*}[name=Proposition, numbered=false]
    \newkeytheorem{claim}[name=Claim, numbered=false]
    \newkeytheorem{fact}[
      sibling=theorem,
      refname={fact,facts},
      Refname={Fact,Facts}
    ]

    \theoremstyle{definition}
    \newkeytheorem{exercise}[
      sibling=theorem,
      refname={exercise,exercises},
      Refname={Exercise,Exercises}
    ]
    \newkeytheorem{exercise*}[name=Exercise, numbered=false]
    \newkeytheorem{example}[sibling=theorem]
    \newkeytheorem{example*}[name=Example, numbered=false]
    \newkeytheorem{definition}[sibling=theorem]
    \newkeytheorem{problem}[
      sibling=theorem,
      refname={problem,problems},
      Refname={Problem,Problems}
    ]

    \theoremstyle{remark}
    \newkeytheorem{remark}[sibling=theorem]
    \newkeytheorem{remark*}[name=Remark, numbered=false]
    \newkeytheorem{theorem*}[name=Theorem, numbered=false]
    \newkeytheorem{fact*}[name=Fact, numbered=false]
    \newkeytheorem{definition*}[name=Definition, numbered=false]
    \newkeytheorem{lemma*}[name=Lemma, numbered=false]

\keys_define:nn { keytheorems/thmuse }
  {
    number .code:n =
      { \setcounter{theorem}{ \int_eval:n { #1 - 1 } } },
  }

\cs_set_eq:NN \c@equation \c@theorem
\cs_set_eq:NN \c@figure \c@theorem

    \NewDocumentEnvironment{solution}{O{Solution}}
      { \begin{proof}[#1] }
      { \end{proof} }
\usepackage{comment}

\usepackage{enumitem}
\setlist[enumerate,1]{
  font=\normalfont,
  label=\textup{(\roman*)},
  listparindent=\parindent
}
\usepackage[protrusion=true]{microtype}

\AddToHook{begindocument/end}{%
  \lefthyphenmin=2\relax
  \righthyphenmin=2\relax
}

\usepackage[margin=1in]{geometry}

\cs_set:Npn \footnoterule
{
  \kern \dimexpr \footnotesep - 11.4pt \relax
  \hrule \@width 5pc \@height .4pt
  \kern \dimexpr 11pt - \footnotesep \relax
}

\AtBeginBibliography{
  \ifx\addresses\@empty\else
    \@endparpenalty\@M
  \fi
}

\ProvideDocumentCommand{\orcid}{m}{}

\yjrefs_set_pdf_metadata_sources:nn { \@title } { \authors }
\ExplSyntaxOff
\makeatother
\title[Gamma-integral FJRW periods]{Gamma-integral FJRW periods and critical $L$-values}

\author[Wu-yen Chuang]{Wu-yen Chuang\orcid{0000-0003-3230-3252}}
\address{Department of Mathematics and TIMS, National Taiwan University, Taipei, Taiwan}
\email{wychuang@gmail.com}

\author[Yi-Jing Tseng]{Yi-Jing Tseng\orcid{0009-0008-8349-6772}}
\address{Department of Mathematics, National Taiwan University, Taipei, Taiwan}
\email{yjtseng.math@gmail.com}


\begin{document}

\begin{abstract}
  For a difference of graded Koszul classes in the sextic Landau--Ginzburg model, the Fan--Jarvis--Ruan--Witten (FJRW) unit pairing of the Gamma-integral flat section equals $-648/(2\pi i)^4$ times the exponential period of the primitive form. At the Fermat fiber the rapid-decay cycle maps to an integral compact class with normalized period $L(f_{\mathsf{108.4.a.c}},3)$. For the sum of the same Koszul classes, the unit pairing vanishes at the Fermat point and its first derivative in the marginal flat coordinate, multiplied by $4\pi^2i/(9\sqrt3)$, gives $L(f_{\mathsf{27.2.a.a}},1)$. A cylinder correspondence with the Fermat cubic $F_3$ splits off $h^1(F_3)(-1)$ from the middle motive. We determine the saturated lattices in both Betti planes and compute the cokernel $(\mathbb Z/3\mathbb Z)^2$ of the map from rapid-decay to compact homology.
\end{abstract}

\maketitle

\section{Introduction}

Consider the sextic Landau--Ginzburg model
\begin{equation}\label{sextic-model}
  W=u^3+x_1^6+x_2^6+x_3^6+x_4^6,
  \qquad
  Y=\{W=0\}\subset\mathbb P(2,1,1,1,1),
  \qquad
  G=\angbr*{J_W}.
\end{equation}
Here $J_W$ is the exponential grading element. Put $m=ux_1x_2x_3x_4$ and $Y_a=\{W-am=0\}\subset\mathbb P(2,1,1,1,1)$. Let $\SL_W$ be the determinant-one diagonal symmetry group of $W$. Fix a maximal projective crepant partial resolution of the ambient toric quotient by $\SL_W/G$, and let $X_a$ be the strict transform of $Y_a/(\SL_W/G)$.

With $z=a^{-6}$, the large-complex-structure limit $z=0$ mirrors large radius in ambient Gromov--Witten theory on $Y$. The smooth Fermat fiber $X_0$ at $a=0$ ($z=\infty$) mirrors the Landau--Ginzburg point in the narrow part of FJRW theory for $(W,G)$.

Chiodo, Iritani, and Ruan identify the narrow Gamma-integral subsystem generated by graded Koszul factorizations with the residual B-model vanishing-cycle integral structure near $a=0$ \cite[Corollary~1.4]{chiodo-2014-77e8bad8}. For the degree-three modular projector $p_X$, we previously identified $(X_0,p_X,0)$ with the motive of the weight-four newform $f_{\mathsf{108.4.a.c}}$ of level $108$ \cite{lmfdb-2016-9e768d50} and evaluated its uncompleted critical value $L(f_{\mathsf{108.4.a.c}},3)$ \cite[Theorem~4.29 and Corollary~4.50]{chuang-2026-4da34a62}. Its Betti realization has type $(3,0)+(0,3)$ \cite[Proposition~4.41]{chuang-2026-4da34a62}. We ask which Koszul classes give the periods of this modular summand and its complement, and how their cycles sit in integral homology.

Let $\mathcal K$ be the coordinate Koszul factorization of $W$. The Chern character of $\mathcal E=\mathcal K\oplus\mathcal K(3)[1]$ selects the narrow sectors of degrees zero and three. Its numerical class is $2p_-([\mathcal K])$, where $p_-$ projects onto the negative eigenspace of the shift by three. Under the period marking, $p_-$ projects onto the modular plane by \zcref{fermat-betti-projector}. Write $\mathscr Z_{\mathcal E}(s)$ for the Gamma-integral unit pairing on the marginal slice, with $s(a)=A_1(-a)/A_0(-a)$ as in \eqref{A0-definition}. With $\hbar$ the formal parameter, the primitive-form calculation in \zcref{restricted-primitive-form} and the narrow $I$--$J$ identity \eqref{j-A-comparison} identify the primitive form multiplied by $e^{-am/\hbar}$ with the FJRW $J$-function on the slice divided by $\hbar$.

Let $\Gamma_{\mathcal E}$ be the product of ray differences minus its image under $x_1\mapsto -x_1$, with transport $\Gamma_{\mathcal E}(a)$. For the volume form $\omega_5$ in coordinate order $(u,x_1,\ldots,x_4)$, \zcref{mirror-oscillatory-period} gives the identity of germs at $a=0$
\begin{equation*}
  \mathscr Z_{\mathcal E}(s(a))
  =-\frac{648}{(2\pi i)^4}
  \int_{\Gamma_{\mathcal E}(a)}e^{-(W-am)}\frac{\omega_5}{A_0(-a)}.
\end{equation*}

Let $\delta_V$ be the marked compact cycle of the Orlov image $V=\Phi_1(\mathcal E)$ on the branch \eqref{continuation-branch}, and let $\Omega_6$ be the Fermat residue in \eqref{fermat-residue-forms}. Our main result is the identity at the Fermat fiber
\begin{equation}
  \begin{split}
    \frac{\pi^3i}{27}\mathscr Z_{\mathcal E}(0)
    &=\frac{3}{2\pi i}\int_{\Gamma_{\mathcal E}}e^{-W}\omega_5\\
    &=-\frac1{216}\int_{\delta_V}\Omega_6
    =L(f_{\mathsf{108.4.a.c}},3).
  \end{split}
\end{equation}
The first equality specializes the comparison between the primitive form and FJRW theory to $a=0$, where $A_0(0)=1$. The second uses \zcref{fermat-compact-cycle}, which sends $\Gamma_{\mathcal E}$ to $-\delta_V$ in rational homology and fixes the period scale. The last is the modular evaluation \eqref{marked-fermat-period} in the normalization of \cite[Corollary~4.50]{chuang-2026-4da34a62}. The marked class and its rotation lift integrally and give a basis of the saturated modular lattice in homology modulo torsion, with intersection $2$ in this order by \zcref{saturated-fermat-lattice}. The marginal FJRW potential governs the normalized variation by \zcref{normalized-period-variation}.

Along the upper bank of the negative mirror axis in \eqref{continuation-branch}, the Gromov--Witten coordinate tends to $\zeta_6=e^{\pi i/3}$ as $s\to0$. After continuation and rescaling, the two Orlov periods recover the FJRW pairings by \eqref{exact-charge-flat-section} and \eqref{complementary-charge-continuation}. The same continuation compares the geometric and oscillatory periods in \eqref{marked-oscillatory-germ}.

To reach $H^{2,1}(X_0)\oplus H^{1,2}(X_0)$, we take the sum $\mathcal E_+=\mathcal K\oplus\mathcal K(3)$, which selects the narrow sectors of degrees one and two. Its marked cycle is invariant under the involution induced by $x_1\mapsto -x_1$ and has Poincar\'e dual in this plane by \zcref{fermat-compact-cycle}. The holomorphic period vanishes at $a=0$, and the first $a$-derivative detects the cycle. The real period of the Fermat cubic evaluates the first derivative of the unit pairing at $s=0$ in terms of the critical value of the level-$27$ newform, as in \eqref{complementary-critical-value}. The marked cycle and its rotation generate a sublattice of index nine. Their thirds form a basis of the saturated lattice by \zcref{complementary-saturation}.

The cylinder correspondence with the Fermat cubic $F_3$ identifies the complementary motive with $h^1(F_3)(-1)$, giving the middle-motive decomposition in \zcref{sextic-middle-motive} together with \cite[Theorem~4.29]{chuang-2026-4da34a62}. The residue trace and period matrices give the normalization in \zcref{sextic-complementary-normalization}. The $\SL_W$-coinvariants of rapid-decay homology embed in compact homology with cokernel $(\mathbb Z/3\mathbb Z)^2$ by \zcref{sextic-integral-kernel}.

We compute the primitive form and the Koszul periods in \zcref{primitive-forms,gamma-integral-charge}. We then continue the Gromov--Witten periods in \zcref{geometric-continuation} and compare the rapid-decay cycles with compact homology in \zcref{compact-fermat-comparison}.

\section{The primitive form and the narrow part of FJRW theory}\label{primitive-forms}

\subsection{State spaces and the quantum connection}

For the sextic $W$ in \eqref{sextic-model}, write $q_0=1/3$ and $q_1=\cdots=q_4=1/6$ for the weights of $u,x_1,\ldots,x_4$. The diagonal symmetry group is $G_W=\mu_3\times\mu_6^4$, and $G=\angbr*{J_W}$ is generated by $J_W=\operatorname{diag}(e^{2\pi iq_0},\ldots,e^{2\pi iq_4})$. Since $W$ is Fermat, $W^T=W$, and the dual group of $G$ is the determinant kernel $\SL_W=G_W\cap\SL_5(\mathbb C)$ \cite[Section~2.7]{krawitz-2010-b63cd8a5}. The determinant maps onto $\mu_6$ by scaling $x_1$, so $\SL_W$ has order $648$.

For $g\in G$, let $N_g=\dim_{\mathbb C}\operatorname{Fix}(g)$. For sufficiently large real $c$, the state space is
\begin{equation*}
  \mathcal H_{W,G}=\bigoplus_{g\in G}H^{N_g}\mleft(\operatorname{Fix}(g),\setc*{x\in\operatorname{Fix}(g)}{\rmRe W(x)>c};\mathbb C\mright)^G.
\end{equation*}
In the presentation by Jacobian monomials times top forms, the group acts on both factors. A sector is \emph{narrow} when $N_g=0$ and is otherwise \emph{broad}. Write the eigenvalues of $g$ as $e^{2\pi i\Theta_j(g)}$, with $0\leq\Theta_j(g)<1$. A state $\alpha$ in the $g$-sector has degree $\deg_{\mathbb C}\alpha=N_g/2+\sum_j\Theta_j(g)-\sum_jq_j$. The central charge is $\widehat c_W=5-2\sum_jq_j=3$. The unit $\mathbf1$ is the degree-zero class in the $J_W$-sector. A degree-one state is \emph{marginal}.

Write $(\, ,\,)$ for the FJRW pairing of \cite[pp.~38--39]{fan-2013-d0305bfd} scaled by $1/6$ as in \cite[eq.~(4)]{chiodo-2014-77e8bad8}. We use the same factor for the genus-zero classes $\Lambda^{W,G}_{0,n}$ on $\overline{\mathcal M}_{0,n}$ from \cite[Definition~4.2.1]{fan-2013-d0305bfd}, as in the degree-six case of \cite[before eq.~(11)]{chiodo-2014-77e8bad8}. For $n\geq3$ and integers $k_i\geq0$, the descendant correlators \cite[Definition~4.2.6]{fan-2013-d0305bfd} are
\begin{equation*}
  \angbr*{\alpha_1\psi_1^{k_1},\ldots,\alpha_n\psi_n^{k_n}}^{W,G}_{0,n}
  =\int_{\overline{\mathcal M}_{0,n}}\Lambda^{W,G}_{0,n}(\alpha_1,\ldots,\alpha_n)\prod_{i=1}^n\psi_i^{k_i}.
\end{equation*}
Here $\psi_i$ is the cotangent class at the stabilized marking. The dimension constraint is
\begin{equation*}
  -\widehat c_W+\sum_i\deg_{\mathbb C}\alpha_i+\sum_i k_i=n-3.
\end{equation*}

For $t$ in the narrow part, the product preserves the narrow part \cite[Proposition~2.8]{chiodo-2014-77e8bad8}. In a homogeneous basis of that part $\{T_i\}$ with dual basis $\{T^i\}$, write $t=\sum_i t^iT_i$. The genus-zero potential and product are
\begin{align*}
  \mathcal F_0^{\mathrm{FJRW}}(t)&=\sum_{n=3}^\infty\frac1{n!}\angbr*{t,\ldots,t}^{W,G}_{0,n},\\
  (T_i\bullet_t T_j,T_k)&=\partial_i\partial_j\partial_k\mathcal F_0^{\mathrm{FJRW}}(t).
\end{align*}

To pair a flat section with the unit, we use the $J$-function with cotangent class $\psi$ at the last marking.
\begin{equation*}
  J(t,\hbar)=\hbar\mathbf1+t+\sum_i T^i\sum_{n=2}^\infty\frac1{n!}\angbr*{t,\ldots,t,\frac{T_i}{\hbar-\psi}}_{0,n+1}.
\end{equation*}
Our quantum connection is $\nabla_{\partial_{t^i}}=\partial_{t^i}+\hbar^{-1}(T_i\bullet_t)$. Write $\mathsf L(t,\hbar)$ for the solution $L(t,z)$ of \cite[eq.~(20)]{chiodo-2014-77e8bad8}, normalized by $\mathsf L(0,\hbar)=\id$. Thus
\begin{equation*}
  \mathsf L(t,\hbar)\alpha=\alpha+\sum_{n=1}^\infty\sum_{b=0}^\infty\sum_i\frac{\angbr*{\alpha\psi^b,t,\ldots,t,T_i}_{0,n+2}}{n!(-\hbar)^{b+1}}T^i.
\end{equation*}
For the sextic theory $(W,\angbr*{J_W})$, the genus-zero string equation and topological recursion relations \cite[Theorem~4.2.9]{fan-2013-d0305bfd} give the unit and adjoint identities in the sign convention of \cite[Propositions~2.7 and~3.15]{chiodo-2014-77e8bad8},
\begin{equation*}
  \mathsf L(t,\hbar)J(t,\hbar)=\hbar\mathbf1,
  \qquad
  \mathsf L(t,-\hbar)^*\mathsf L(t,\hbar)=\id.
\end{equation*}
Here the adjoint is taken with respect to the FJRW pairing. For any constant state $v$, these identities imply
\begin{equation}\label{scalar-from-j}
  \mleft(\mathbf1,\mathsf L(t,1)v\mright)=\mleft(\frac{J(t,-1)}{-1},v\mright).
\end{equation}

\subsection{Good bases and primitive forms}

Put $F=W+\sigma m$ and $\omega_5=\dd u\wedge\dd x_1\wedge\cdots\wedge\dd x_4$. With $\hbar$ the formal variable $z$ of \cite[Section~2.2.1]{he-2022-baad4f65}, the Brieskorn lattice for $e^{F/\hbar}$ is the top cohomology of $(\Omega^\bullet\cdbr{\hbar}\cdbr{\sigma},\hbar\dd+\dd F\wedge)$, where $\Omega^\bullet$ consists of germs of holomorphic forms at the origin in the five variables. Its reduction modulo $\hbar$ is $\operatorname{Jac}(F)\omega_5$. The standard monomial forms with exponents at most one in $u$ and four in each $x_i$ give a good basis at $W$ \cite[Definition~2.9 and Theorem~2.10]{he-2022-baad4f65}. Write $B$ for their full $1250$-dimensional span, so the undeformed lattice is $B\cdbr{\hbar}$.

Restrict the primitive form associated with $B$ from the miniversal base to the $m$-slice. It satisfies \cite[Theorem~2.12]{he-2022-baad4f65}
\begin{equation}\label{primitive-factorization}
  \zeta\in B\cdbr{\hbar}\cdbr{\sigma},
  \qquad
  e^{\sigma m/\hbar}\zeta\in[\omega_5]+\hbar^{-1}B[\hbar^{-1}]\cdbr{\sigma}.
\end{equation}
The second condition is evaluated in the undeformed lattice with $\hbar$ inverted coefficientwise. Multiplication by the exponential carries the deformed complex to the undeformed one:
\begin{equation}\label{twisted-complex-comparison}
  (\hbar\dd+\dd W\wedge)(e^{\sigma m/\hbar}\alpha)
  =e^{\sigma m/\hbar}(\hbar\dd+\dd F\wedge)\alpha.
\end{equation}
At the first nonzero $\sigma$-degree in the difference of two solutions, the exponential acts by its constant term $1$. That coefficient lies in $B\cdbr{\hbar}\cap\hbar^{-1}B[\hbar^{-1}]=0$, so the solution is unique. The coefficient of $\hbar^{-1}$ in the monomial direction $[m\omega_5]$ gives the marginal flat coordinate \cite[eqs.~(2.7)--(2.8)]{he-2022-baad4f65}.

\subsection{The sextic marginal deformation}\label{fermat-invariant-basis}

Twisted exactness for the one-variable potential $x^d$ gives
\begin{equation}\label{fermat-reduction}
  [x^{r+d}\dd x]=-\hbar\frac{r+1}{d}[x^r\dd x]\quad(r\geq0),
  \qquad [x^{d-1}\dd x]=0 .
\end{equation}
For the Fermat sum these reductions apply separately in each variable.

The classes $[b_j\omega_5]$ form a basis of the $\SL_W$-invariant Jacobian top-form space at $W$, where $b_0=1$, $b_1=m$, $b_2=\prod_{i=1}^4x_i^3$, and $b_3=u\prod_{i=1}^4x_i^4$. The monomials have weighted degrees $0,1,2,3$. A Jacobian monomial $u^{r_0}\prod_{i=1}^4x_i^{r_i}$ has $0\leq r_0\leq1$ and $0\leq r_i\leq4$. Its top form transforms by the character $\lambda\mapsto\lambda_0^{r_0+1}\prod_{i=1}^4\lambda_i^{r_i+1}$ of $\mu_3\times\mu_6^4$. The annihilator of $\SL_W$ is generated by the determinant character. Thus the form is invariant precisely when $r_0+1\equiv k\pmod3$ and $r_i+1\equiv k\pmod6$ for $1\leq i\leq4$ and some common $k\bmod6$. For $b_j\omega_5$ this gives $(k_0,k_1,k_2,k_3)=(1,2,4,5)$.

Put $\mathcal A=\{1/6,1/3,2/3,5/6\}$. With the hypergeometric coefficient convention of \cite[eq.~(16.2.1)]{dlmf-2010-fa11482d}, define
\begin{equation*}
  U_\beta(v)={}_4F_3\vargs*{
    \begin{matrix}\beta,\beta,\beta,\beta\\(1+\beta-\delta)_{\delta\in\mathcal A\setminus\{\beta\}}
  \end{matrix}}{v},
  \qquad \beta\in\mathcal A.
\end{equation*}
For $v=\sigma^6/11664$, put
\begin{equation}\label{A0-definition}
  \begin{aligned}
    A_0(\sigma)&=U_{1/6}(v), & A_1(\sigma)&=\sigma U_{1/3}(v),\\
    A_2(\sigma)&=-\frac{\sigma^3}{18}U_{2/3}(v), &
    A_3(\sigma)&=-\frac{\sigma^4}{36}U_{5/6}(v).
  \end{aligned}
\end{equation}
\begin{proposition}\label{restricted-primitive-form}
  For the standard monomial good basis,
  \begin{equation}\label{sextic-expansion}
    e^{\sigma m/\hbar}[\omega_5]=\sum_{j=0}^3\hbar^{-j}A_j(\sigma)[b_j\omega_5].
  \end{equation}
  On the slice, the primitive form is $[\omega_5]/A_0(\sigma)$. The marginal flat coordinate is $A_1(\sigma)/A_0(\sigma)$.
\end{proposition}

\begin{proof}
  Put $E_n=[m^n\omega_5]/(n!\hbar^n)$ for $n\geq0$. Applying \eqref{fermat-reduction} twice in $u$ and once in each $x_i$ gives
  \begin{align}
    [m^{n+6}\omega_5]&=\hbar^6\frac{(n+1)^5(n+4)}{11664}[m^n\omega_5],\notag\\
    E_{n+6}&=\frac{(n+1)^4}{11664(n+2)(n+3)(n+5)(n+6)}E_n.\label{sextic-coefficient-recurrence}
  \end{align}
  The six initial values are
  \begin{equation*}
    \begin{gathered}
      E_0=[b_0\omega_5],\qquad E_1=\hbar^{-1}[b_1\omega_5],\qquad E_2=0,\\
      E_3=-\frac{\hbar^{-2}}{18}[b_2\omega_5],\qquad
      E_4=-\frac{\hbar^{-3}}{36}[b_3\omega_5],\qquad E_5=0 .
    \end{gathered}
  \end{equation*}
  The $u^2$ relation gives $E_2=E_5=0$. The two higher nonzero values use $[u^3\dd u]=-\hbar[\dd u]/3$ and $[u^4\dd u]=-2\hbar[u\dd u]/3$. For $r\in\{0,1,3,4\}$, $\beta=(r+1)/6$, and $n=r+6k$, the coefficient ratio in $\sigma^rU_\beta(\sigma^6/11664)$ is
  \begin{equation*}
    \frac{(k+\beta)^4}{11664(k+1)\prod_{\delta\in\mathcal A\setminus\{\beta\}}(k+1+\beta-\delta)}
    =\frac{(n+1)^4}{11664(n+2)(n+3)(n+5)(n+6)}.
  \end{equation*}
  Thus the four series in \eqref{A0-definition} reproduce the coefficients of the exponential with these initial values.

  In \eqref{sextic-expansion} the nonnegative part is $A_0[\omega_5]$. Since $A_0(0)=1$, division by $A_0$ imposes the constant term in \eqref{primitive-factorization}. This gives $\zeta=[\omega_5]/A_0(\sigma)$ by uniqueness. The coefficient of $\hbar^{-1}[m\omega_5]$ in $e^{\sigma m/\hbar}\zeta$ is $A_1(\sigma)/A_0(\sigma)$.
\end{proof}

The four series converge for $\abs*{\sigma}^6<11664$, and $A_0$ is nonzero near the origin.

\subsection{The narrow mirror map and potential}

For $G=\angbr*{J_W}\cong\mu_6$, the narrow sectors are $J_W^k$ for $k=1,2,4,5$. In the $J_W^k$-sector take $\phi_{k-1}=1\in H^0(\{0\},\mathbb C)$ as in \cite[Section~2.1.1]{chiodo-2014-77e8bad8}. These states have complex degrees $0,1,2,3$, respectively, and $(\phi_{k-1},\phi_{5-k})=1/6$. Thus $\phi_0$ is the unit and $\phi_1$ is marginal. The identity sector contains the invariant volume form. The fixed locus of $J_W^3$ is the $u$-axis, with restricted potential $u^3$. On the forms $\dd u$ and $u\dd u$ of its Jacobian sector, $J_W$ acts by the two nontrivial cube roots of unity. The invariant $J_W^3$-sector is therefore zero. For $W-am$ we take $\sigma=-a$.

In \cite[eq.~(40)]{chiodo-2014-77e8bad8}, the variables $u,z$ correspond here to $a,\hbar$. The non-equivariant narrow $I$-function is
\begin{equation*}
  I_{\mathrm{FJRW}}(a,\hbar)
  =\hbar\sum_{\substack{k\geq1\\k\bmod6\in\{1,2,4,5\}}}
  \frac{a^k}{(k-1)!(-\hbar)^{k-1}}
  \prod_{j=0}^4
  \prod_{\substack{0<b<kq_j\\b\equiv kq_j\pmod1}}(-b\hbar)\phi_{(k\bmod6)-1}.
\end{equation*}
In $I_{\mathrm{FJRW}}/(a\hbar)$, the coefficient of $a^n$ uses $k=n+1$. Increasing $k$ by six appends $-\hbar(n+1)/3$ and $-\hbar(n+4)/3$ in the $u$-factor and $-\hbar(n+1)/6$ in each $x_i$-factor. Cancelling these against the added factorial and $(-\hbar)^6$ gives the same coefficient ratio as \eqref{sextic-coefficient-recurrence}. The initial coefficients for $n=0,1,3,4$ are $\phi_0$, $-\hbar^{-1}\phi_1$, $\hbar^{-2}\phi_3/18$, and $-\hbar^{-3}\phi_4/36$, the images of $(-1)^n[m^n\omega_5]/(n!\hbar^n)$ under $[b_j\omega_5]\mapsto \phi_{k_j-1}$. The other classes of $n$ modulo six are absent. Consequently
\begin{equation*}
  I_{\mathrm{FJRW}}(a,\hbar)=a\left(\hbar A_0(-a)\phi_0+A_1(-a)\phi_1+\hbar^{-1}A_2(-a)\phi_3+\hbar^{-2}A_3(-a)\phi_4\right).
\end{equation*}
Taking the non-equivariant limit of the projection of the twisted mirror identity to the narrow sectors \cite[Theorem~3.10 and eq.~(46)]{chiodo-2014-77e8bad8} gives
\begin{equation}\label{j-A-comparison}
  J(s(a)\phi_1,\hbar)=\frac{I_{\mathrm{FJRW}}(a,\hbar)}{aA_0(-a)},
  \qquad
  s(a)=\frac{A_1(-a)}{A_0(-a)}=-a+O(a^7).
\end{equation}

The basis identification $[b_j\omega_5]\mapsto \phi_{k_j-1}$ carries
\begin{equation*}
  e^{-am/\hbar}\frac{[\omega_5]}{A_0(-a)}
  \quad\text{to}\quad
  \frac{J(s(a)\phi_1,\hbar)}{\hbar}
\end{equation*}
by \eqref{sextic-expansion} and \eqref{j-A-comparison}. This comparison uses the invariant untwisted forms for $(W^T,\SL_W)$ and the narrow sectors for $(W,G)$.

Put $\mathcal F(s)=\mathcal F_0^{\mathrm{FJRW}}(s\phi_1)$. The dimension constraint and the state $6\phi_1$ dual to $\phi_3$ give
\[
  J(s\phi_1,\hbar)=\hbar \phi_0+s\phi_1+\frac{6\mathcal F'(s)}{\hbar}\phi_3+\frac{J_4(s)}{\hbar^2}\phi_4,
  \qquad J_4(0)=0,
\]
where $J_4$ is the coefficient of $\phi_4/\hbar^2$ and $6\mathcal F'(s)$ comes from the primary correlators with last insertion $6\phi_1$. On the slice, differentiate $\mathsf L J=\hbar \phi_0$ and use $\partial_s\mathsf L=-\hbar^{-1}(\phi_1\bullet_{s\phi_1})\mathsf L$. Since $\phi_1\bullet_{s\phi_1}\phi_0=\phi_1$, this gives $\partial_sJ=\mathsf L^{-1}\phi_1$. The adjoint identity yields
\[
  \mleft(J(s\phi_1,-\hbar),\partial_sJ(s\phi_1,\hbar)\mright)
  =-\hbar(\phi_0,\phi_1)=0 .
\]
Multiplying the expansion of this pairing by $6\hbar$ gives $-J_4'(s)+6s\mathcal F''(s)-6\mathcal F'(s)=0$. By $J_4(0)=\mathcal F(0)=0$, we have $J_4(s)=6(s\mathcal F'(s)-2\mathcal F(s))$. Comparing coefficients in \eqref{j-A-comparison} gives
\begin{equation}\label{potential-coefficients}
  \frac{A_2(-a)}{A_0(-a)}=6\mathcal F'(s),
  \qquad
  \frac{A_3(-a)}{A_0(-a)}=6\left(s\mathcal F'(s)-2\mathcal F(s)\right),
  \qquad s=s(a).
\end{equation}
Combining the two identities in \eqref{potential-coefficients} gives
\begin{equation*}
  \mathcal F(s(a))
  =\frac{A_1(-a)A_2(-a)-A_0(-a)A_3(-a)}{12A_0(-a)^2}.
\end{equation*}
The resulting potential has expansion $\mathcal F(s)=-s^4/432+O(s^{10})$. With the pairing scaled by $1/6$, its leading coefficient gives the primary correlator $\angbr*{\phi_1,\phi_1,\phi_1,\phi_1}^{W,\angbr*{J_W}}_{0,4}=-1/18$.

\section{The Koszul classes and their periods}\label{gamma-integral-charge}

\subsection{Graded Koszul classes}

Let $R=\mathbb C[u,x_1,\ldots,x_4]$ with internal degrees $2,1,1,1,1$. We use $M(r)_n=M_{n+r}$ for graded modules. A graded factorization $E$ of $W$ consists of finitely generated graded free modules $E^i$ with degree-zero maps $\delta_i\colon E^i\to E^{i+1}$, where $E^{i+2}=E^i(6)$, $\delta_{i+2}=\delta_i(6)$ and $\delta_{i+1}\delta_i=W\id$ \cite[Definition~4.1]{chiodo-2014-77e8bad8}.

For the coordinate Koszul factorization, put $x_0=u$. The entries $q_j\partial_{x_j}W$ are $u^2,x_1^5,\ldots,x_4^5$. Let $e_j$ be exterior generators of internal degree $-\deg(q_j\partial_{x_j}W)$. In the grading of \cite[Definition~4.3]{chiodo-2014-77e8bad8},
\begin{equation}\label{koszul-introduction}
  \mathcal K=\{q_j\partial_{x_j}W,x_j\}_0,\qquad
  \mathcal K^i=\bigoplus_{\substack{0\leq k\leq5\\k\equiv i\bmod 2}}
  \left(R\otimes\bigwedge\nolimits^k\!\left(\bigoplus_{j=0}^4\mathbb C e_j\right)\right)(3(i-k)).
\end{equation}
The differential is the restriction of
\[
  \delta=\sum_{j=0}^4\bigl(q_j\partial_{x_j}W\cdot e_j\wedge+x_j\iota(e_j^*)\bigr),
\]
where $\iota(e_j^*)$ contracts by the dual generator. The shifts make the exterior and contraction terms, of unshifted degrees zero and six, degree zero from $\mathcal K^i$ to $\mathcal K^{i+1}$. Each family of operators anticommutes, and the anticommutator of $e_j\wedge$ with $\iota(e_k^*)$ is $\delta_{jk}\id$. Thus $\delta^2=W\id$.

The internal shift $\mathcal K(r)$ replaces $\mathcal K^i$ by $\mathcal K^i(r)$ with the same matrix entries. The shift $[1]$ uses $\mathcal K^{i+1}$ and $-\delta_{i+1}$ in degree $i$. Thus $\mathcal E=\mathcal K\oplus\mathcal K(3)[1]$ has modules $\mathcal K^i\oplus\mathcal K^{i+1}(3)$ and differential $\operatorname{diag}(\delta_i,-\delta_{i+1}(3))$. Its numerical class is $[\mathcal K]-[\mathcal K(3)]$.

Write $\operatorname{ch}(E)_k=c_k(E)\phi_{k-1}$ for the narrow component of the Chern character of $E$. The degree-$n$ action of $\zeta_6$ is multiplication by $\zeta_6^{-n}$ in the convention of \cite[Remark~4.2]{chiodo-2014-77e8bad8}. The internal shift $(r)$ changes the degree to $n-r$, so the equivariant supertrace in sector $k$ acquires $\zeta_6^{rk}$. The character formula for \eqref{koszul-introduction} is
\begin{equation*}
  \operatorname{ch}(\mathcal K(r))_k
  =\zeta_6^{rk}(1-\zeta_6^{-2k})(1-\zeta_6^{-k})^4\phi_{k-1},
  \qquad k\in\{1,2,4,5\},
\end{equation*}
with support on the narrow sectors \cite[Example~4.5]{chiodo-2014-77e8bad8}.

The values of $c_k(\mathcal K)$ for $k=1,2,4,5$ are $-i\sqrt3$, $9i\sqrt3$, $-9i\sqrt3$, and $i\sqrt3$, respectively. The homological shift reverses the sign of the second summand. Since $\zeta_6^{3k}=(-1)^k$, the $k$th component of $\operatorname{ch}(\mathcal E)$ is $(1-(-1)^k)c_k(\mathcal K)\phi_{k-1}$. The two surviving components give
\begin{equation*}
  \operatorname{ch}(\mathcal E)=-2i\sqrt3 \phi_0+2i\sqrt3 \phi_4.
\end{equation*}
Since $(6)=[2]$ in the graded matrix-factorization category, the internal shift by three is an involution on numerical classes. On the rational numerical $K$-group generated by the Koszul objects its negative eigenspace has projector
\begin{equation}\label{categorical-projector}
  p_-([E])=\frac{[E]-[E(3)]}{2}.
\end{equation}
It selects the components along $\phi_0$ and $\phi_4$, and $[\mathcal E]=2p_-([\mathcal K])$.

The Chern characters of $\mathcal E$ and its internal shift $\mathcal E(1)$ span $\mathbb C \phi_0+\mathbb C \phi_4$. For objects whose Chern characters are supported in the narrow sectors, \cite[Theorem~4.6]{chiodo-2014-77e8bad8} specializes the equivariant Riemann--Roch formula of \cite[Theorem~4.2.1]{polishchuk-2012-0ca3eb10} to
\begin{equation*}
  \chi(E,F)=\frac16\sum_{k\in\{1,2,4,5\}}\frac{c_k(E)c_{6-k}(F)}{(1-\zeta_6^{2k})(1-\zeta_6^k)^4}.
\end{equation*}
Substitution gives
\begin{equation*}
  \mleft(\chi(\mathcal E(r),\mathcal E(r'))\mright)_{r,r'=0,1}
  =
  \begin{pmatrix}0&-2\\2&0
  \end{pmatrix}.
\end{equation*}
The Euler pairing on the rational span of $[\mathcal E]$ and $[\mathcal E(1)]$ is nondegenerate.

\subsection{The FJRW flat section}

On $\phi_{k-1}$ the FJRW Gamma class acts by the scalar $\widehat\Gamma_k=\prod_{j=0}^4\Gamma(1-\Theta_j(J_W^k))$. The factors on $\phi_4$ and $\phi_0$ are $\widehat\Gamma_5=\Gamma(1/3)\Gamma(1/6)^4$ and $\widehat\Gamma_1=\Gamma(2/3)\Gamma(5/6)^4$. Write $\operatorname{inv}^*\phi_{k-1}=\phi_{5-k}$ for sector inversion. For a graded factorization $E$ with narrow Chern character, the flat section of \cite[Definition~2.19]{chiodo-2014-77e8bad8} is
\begin{equation*}
  \mathfrak s(E)(t,\hbar)
  =\frac1{(2\pi i)^{\widehat c_W}}\mathsf L(t,\hbar)\hbar^{-\Gr}\widehat\Gamma_{\mathrm{FJRW}}\mleft((2\pi i)^{\deg_0/2}\operatorname{inv}^*\operatorname{ch}(E)\mright).
\end{equation*}
On the FJRW state space, $\Gr$ acts by the complex degree and $\deg_0=-2\id$. In Gromov--Witten theory, $\deg_0$ acts by the real cohomological degree. On the slice the unit pairing is $\mathscr Z_E(s)=\mleft(\phi_0,\mathfrak s(E)(s\phi_1,1)\mright)$.

\subsection{The rapid-decay cycle}

For $d=3,6$, let $\gamma_d=\mathbb R_{\geq0}-e^{2\pi i/d}\mathbb R_{\geq0}$ with both rays oriented away from the origin. Put $C=\gamma_3\times\gamma_6^{\times4}$ with the product orientation in the order $(u,x_1,x_2,x_3,x_4)$. Let $g$ multiply $x_1$ by $\zeta_6$, fixing the other variables. At $a=0$ the rotated ray chain for $W$ is $C_r=g_*^rC$. Put
\begin{equation*}
  \iota=g^3,\qquad
  \Gamma_{\mathcal E}=C_0-C_3,\qquad
  \Gamma_+=C_0+C_3 .
\end{equation*}
The finite ray endpoints cancel. On these chains $W$ is real and nonnegative, and truncation at $W=1$ gives the relative cycles used in \zcref{fermat-integral-transfer}.

For a cycle $\Gamma$ in the span of the $C_r$, write $\Gamma(a)$ for its transport to $W-am$. The ray chains themselves represent these transported classes on a small disc. Indeed, on the rays the weighted arithmetic--geometric mean inequality gives $\abs*{m}\leq W/11664^{1/6}$. Thus $\rmRe(W-am)$ grows at least as fast as a positive multiple of $W$, uniformly on compact subdiscs of $\abs*{a}<11664^{1/6}$. Write
\[
  P_\Gamma(a)=\frac{1}{A_0(-a)}\int_{\Gamma(a)}e^{-(W-am)}\omega_5
\]
on a smaller disc with $A_0(-a)\ne0$.

\begin{proposition}\label{mirror-oscillatory-period}
  For every integer $r$, the normalized period satisfies the identity of analytic germs
  \begin{equation}\label{period-flat-comparison}
    \mathscr Z_{\mathcal K(r)}(s(a))=-\frac{648}{(2\pi i)^4}P_{C_r}(a).
  \end{equation}
\end{proposition}

\begin{proof}
  Integrating the two rays gives
  \[
    \int_{\gamma_d} e^{-x^d}x^{n-1}\dd x
    =(1-e^{2\pi in/d})\frac{\Gamma(n/d)}{d},\qquad n\geq1 .
  \]
  The five factors and the rotation of $x_1$ give
  \begin{align*}
    \int_{C_r}e^{-W}b_j\omega_5
    &=\frac{\zeta_6^{rk_j}}{3888}(1-\zeta_6^{2k_j})(1-\zeta_6^{k_j})^4\widehat\Gamma_{6-k_j}\\
    &=-\frac{\widehat\Gamma_{6-k_j}}{3888}c_{k_j}(\mathcal K(r)).
  \end{align*}
  The last step uses $(1-\zeta_6^{-2k})(1-\zeta_6^{-k})^4=-(1-\zeta_6^{2k})(1-\zeta_6^k)^4$ since $\zeta_6^{-6k}=1$.

  By \eqref{scalar-from-j} and \eqref{j-A-comparison}, the coefficient of $\phi_{k_j-1}$ in $J(s(a)\phi_1,-1)/(-1)$ is $(-1)^jA_j(-a)/A_0(-a)$. Pair it with the $\phi_{5-k_j}$ component of $\mathfrak s(\mathcal K(r))(0,1)$. Since $\mathsf L(0,1)=\id$, sector inversion and the Gamma class give
  \[
    \mathscr Z_{\mathcal K(r)}(s(a))
    =\frac{1}{6(2\pi i)^4}\sum_{j=0}^3
    (-1)^j\frac{A_j(-a)}{A_0(-a)}\widehat\Gamma_{6-k_j}c_{k_j}(\mathcal K(r)).
  \]
  In the exponential period, the decay estimate dominates the absolute Taylor sum of $e^{am}$ on each smaller disc. Integration by parts on the ray differences at $\hbar=-1$ gives \eqref{fermat-reduction}: the finite endpoints cancel and the infinite terms vanish. Thus \eqref{twisted-complex-comparison} and \eqref{sextic-expansion} give
  \begin{align*}
    P_{C_r}(a)
    &=\sum_{j=0}^3(-1)^j\frac{A_j(-a)}{A_0(-a)}\int_{C_r}e^{-W}b_j\omega_5\\
    &=-\frac{1}{3888}\sum_{j=0}^3
    (-1)^j\frac{A_j(-a)}{A_0(-a)}\widehat\Gamma_{6-k_j}c_{k_j}(\mathcal K(r)).
  \end{align*}
  Comparing the two sums gives \eqref{period-flat-comparison}. The factor $648$ is the ratio of the narrow pairing $1/6$ to the ordinary Grothendieck residue pairing on $b_j,b_{3-j}$. The latter is $1/(3\cdot6^4)$ since $b_jb_{3-j}=u\prod_i x_i^4$.
\end{proof}

For $\mathcal E_+=\mathcal K\oplus\mathcal K(3)$ the narrow character is $18i\sqrt3(\phi_1-\phi_3)$. Taking the difference and the sum for $r=0,3$ in \eqref{period-flat-comparison} gives
\begin{equation}\label{complementary-period-comparison}
  \mathscr Z_{\mathcal E}(s(a))=-\frac{648}{(2\pi i)^4}P_{\Gamma_{\mathcal E}}(a),
  \qquad
  \mathscr Z_{\mathcal E_+}(s(a))=-\frac{648}{(2\pi i)^4}P_{\Gamma_+}(a).
\end{equation}
The same argument with $r=1,4$ pairs the shifted objects with the rotated cycles. The numerical moments needed for the compact comparison are
\begin{equation}\label{koszul-ray-moments}
  \begin{gathered}
    3888\int_{\Gamma_{\mathcal E}}e^{-W}b_0\omega_5=2i\sqrt3 \widehat\Gamma_5,
    \qquad
    3888\int_{\Gamma_{\mathcal E}}e^{-W}b_3\omega_5=-2i\sqrt3 \widehat\Gamma_1,\\
    3888\int_{\Gamma_+}e^{-W}b_1\omega_5=-18i\sqrt3 \widehat\Gamma_4,
    \qquad
    3888\int_{\Gamma_+}e^{-W}b_2\omega_5=18i\sqrt3 \widehat\Gamma_2 .
  \end{gathered}
\end{equation}
Here $\widehat\Gamma_2=\Gamma(1/3)\Gamma(2/3)^4$ and $\widehat\Gamma_4=\Gamma(2/3)\Gamma(1/3)^4$. The other moments for $0\leq j\leq3$ vanish by the factors $1\mp(-1)^{k_j}$. Using \eqref{potential-coefficients} in the unit pairings yields
\begin{align}
  \mathscr Z_{\mathcal E}(s)
  &=-\frac{i\sqrt3}{3(2\pi i)^4}
  \bigl(\widehat\Gamma_5+6\widehat\Gamma_1(s\mathcal F'(s)-2\mathcal F(s))\bigr),\label{component-hypergeometric}\\
  \mathscr Z_{\mathcal E_+}(s)
  &=-\frac{3i\sqrt3}{(2\pi i)^4}
  \bigl(\widehat\Gamma_4 s+6\widehat\Gamma_2\mathcal F'(s)\bigr).\label{complementary-unit-pairing}
\end{align}

\subsection{Arithmetic specialization and variation}

By \cite[Corollary~4.50]{chuang-2026-4da34a62},
\begin{equation*}
  L(f_{\mathsf{108.4.a.c}},3)=\frac{\Gamma(1/3)^9}{2^{16/3}3^{3/2}\pi^3}.
\end{equation*}
Reflection and duplication give
\begin{equation}\label{gamma-period-relations}
  \widehat\Gamma_5=432\sqrt3\,\pi L(f_{\mathsf{108.4.a.c}},3),\qquad
  \widehat\Gamma_1=\frac{32\pi^5}{\sqrt3\,\widehat\Gamma_5}=\frac{2\pi^4}{81L(f_{\mathsf{108.4.a.c}},3)}.
\end{equation}
Thus \eqref{component-hypergeometric} gives the arithmetic normalization
\begin{equation}\label{component-origin}
  \mathscr Z_{\mathcal E}(0)
  =-\frac{i\sqrt3\,\widehat\Gamma_5}{3(2\pi i)^4}
  =-\frac{27i}{\pi^3}L(f_{\mathsf{108.4.a.c}},3).
\end{equation}
At $a=0$, \eqref{complementary-period-comparison} gives $L(f_{\mathsf{108.4.a.c}},3)=3P_{\Gamma_{\mathcal E}}(0)/(2\pi i)$. The compact realization of the latter period is given in \zcref{compact-fermat-comparison}. The grading shift also gives $\mathscr Z_{\mathcal E(1)}(0)/\mathscr Z_{\mathcal E}(0)=\zeta_6$, the ratio of the marked compact periods in \eqref{ratio-marked-fermat-cycles}.

\begin{corollary}\label{normalized-period-variation}
  As germs at $a=0$, the marginal FJRW potential satisfies
  \begin{equation}\label{period-variation}
    s(a)\mathcal F'(s(a))-2\mathcal F(s(a))
    =\frac{2916\sqrt3}{\pi^3}L(f_{\mathsf{108.4.a.c}},3)^2
    \left(\frac{P_{\Gamma_{\mathcal E}}(a)}{P_{\Gamma_{\mathcal E}}(0)}-1\right).
  \end{equation}
\end{corollary}

\begin{proof}
  The ray moments in the proof of \zcref{mirror-oscillatory-period} give
  \begin{align*}
    \frac{P_{\Gamma_{\mathcal E}}(a)}{P_{\Gamma_{\mathcal E}}(0)}-1
    &=\frac{\widehat\Gamma_1}{\widehat\Gamma_5}\frac{A_3(-a)}{A_0(-a)}\\
    &=\frac{\pi^3}{2916\sqrt3\,L(f_{\mathsf{108.4.a.c}},3)^2}
    \left(s(a)\mathcal F'(s(a))-2\mathcal F(s(a))\right).
  \end{align*}
  \zcref{koszul-ray-moments} gives $P_{\Gamma_{\mathcal E}}(0)\ne0$. The last equality uses \eqref{potential-coefficients} and \eqref{gamma-period-relations}.
\end{proof}

For the same germ expressed in the local coordinate $s$, \eqref{complementary-period-comparison} and \eqref{component-origin} turn \eqref{period-variation} into
\begin{equation*}
  \frac{\pi^3i}{27}\mathscr Z_{\mathcal E}(s)
  =L(f_{\mathsf{108.4.a.c}},3)+\frac{\pi^3}{2916\sqrt3 L(f_{\mathsf{108.4.a.c}},3)}
  \left(s\mathcal F'(s)-2\mathcal F(s)\right).
\end{equation*}
The $n$th term of $s\mathcal F'-2\mathcal F$ is $(n-2)s^n/n!$ times the genus-zero $n$-point correlator of $\phi_1$. In particular, the normalized pairing starts as $L(f_{\mathsf{108.4.a.c}},3)-\pi^3s^4/(629856\sqrt3 L(f_{\mathsf{108.4.a.c}},3))+O(s^{10})$.

\subsection{The complementary critical value}

The first derivative of the unit pairing at $s=0$ is proportional to $\widehat\Gamma_4$ by \eqref{complementary-unit-pairing}. The Gamma reflection formula gives $\widehat\Gamma_4=(4\pi^2/3)\mathrm B(1/3,1/3)$.
Substituting the cube of $x$ in the real period of $\dd x/y^2$ on the Fermat cubic $x^3+y^3=1$ gives the same beta integral.

The Fermat cubic $F_3$ models $X_0(27)$, with normalized weight-two newform $f_{\mathsf{27.2.a.a}}$ \cite{lmfdb-2016-9e768d50}. The modular parametrization pulls $\dd x/(3y^2)$ back to $2\pi i f_{\mathsf{27.2.a.a}}(\tau)\dd\tau$ \cite[Section~2.4]{li-2018-d24e9fb6}. In the affine coordinates $(x,y)$ of $F_3$, the positive imaginary axis maps to the arc with $y>0$ and $x$ running from $1$ to $0$. The Mellin integral and the beta evaluation give
\begin{equation*}
  L(f_{\mathsf{27.2.a.a}},1)
  =-2\pi i\int_0^{i\infty} f_{\mathsf{27.2.a.a}}(\tau)\dd\tau
  =\frac13\int_0^1\frac{\dd x}{(1-x^3)^{2/3}}
  =\frac19\mathrm B(1/3,1/3)
  =\frac{\Gamma(1/3)^3}{6\sqrt3\,\pi}.
\end{equation*}
Consequently $\widehat\Gamma_4=12\pi^2L(f_{\mathsf{27.2.a.a}},1)$ and $\widehat\Gamma_2 \widehat\Gamma_4=32\pi^5/(9\sqrt3)$. Substitution gives
\begin{equation*}
  \frac{4\pi^2i}{9\sqrt3}\mathscr Z_{\mathcal E_+}(s)
  =L(f_{\mathsf{27.2.a.a}},1)s+\frac{4\pi}{27\sqrt3 L(f_{\mathsf{27.2.a.a}},1)}\mathcal F'(s).
\end{equation*}
Since $\mathcal F'(s)=O(s^3)$, the unit pairing vanishes at $s=0$ and its first derivative gives
\begin{equation}\label{complementary-critical-value}
  L(f_{\mathsf{27.2.a.a}},1)
  =\frac{4\pi^2i}{9\sqrt3}\left.\frac{\dd}{\dd s}\mathscr Z_{\mathcal E_+}(s)\right|_{s=0}.
\end{equation}
The parameter change has $s'(0)=-1$ by \eqref{j-A-comparison}. The narrow Euler pairing gives $\chi(\mathcal E_+,\mathcal E_+(1))=6i\sqrt3(\zeta_6^4-\zeta_6^2)=18$. The compact comparison for these two classes is given below.

\section{Comparison with the Gromov--Witten period}\label{geometric-continuation}

\subsection{The Orlov image and its Gromov--Witten period}

The isolated singularity $W$ has coprime positive integral weights $(2,1,1,1,1)$, each dividing their sum $6$. The sextic $Y$ is smooth. The small quantum connections on the narrow part of FJRW theory and the ambient part of Gromov--Witten theory extend to a common connection, with the Gamma-integral structures related by Orlov equivalence \cite[Theorems~2.23, 2.25, and 4.17]{chiodo-2014-77e8bad8}.

Let $\gamma_1$ be the path from large radius to the Fermat point along the upper bank of the negative $z$-axis. On this branch
\begin{equation}\label{continuation-branch}
  z=-R+i0,
  \qquad R>0,
  \qquad \log z=\log R+\pi i,
  \qquad a=R^{-1/6}e^{-\pi i/6}.
\end{equation}
Transport along $\gamma_1$ uses the Orlov equivalence $\Phi_1$ for the strip $0<\rmIm\log z<2\pi$ \cite[Section~4.3.4]{chiodo-2014-77e8bad8}.

The smooth sextic $Y$ misses the stacky point of the ambient space. Let $H=c_1(\mathcal O_Y(1))$. Its ambient cohomology is spanned by $1,H,H^2,H^3$, with $\int_Y H^3=3$ \cite[eq.~(4.1)]{chuang-2026-4da34a62}.

On the branch \eqref{continuation-branch}, the Orlov image $V=\Phi_1(\mathcal E)$ has numerical class
\begin{equation}\label{orlov-class}
  [V]=[\mathcal O_Y(3)]-4[\mathcal O_Y(2)]+5[\mathcal O_Y(1)]-[\mathcal O_Y]
\end{equation}
and Chern character $\operatorname{ch}(V)=1-H^2$.

Let $\nu$ be the remainder of $r-1$ modulo $6$. The integral weights are $6q_j$. The numerical class in \cite[Proposition~4.11]{chiodo-2014-77e8bad8} is
\begin{equation}\label{koszul-window-formula}
  [\Phi_1(\mathcal K(r))]
  =\sum_{\substack{I\subseteq\{0,1,2,3,4\}\\\sum_{j\in I}6q_j\leq\nu}}(-1)^{\abs*{I}+1}[\mathcal O_Y(1+\nu-\sum_{j\in I}6q_j)].
\end{equation}
For $r=0$ we have $\nu=5$. Exactness of the full coordinate Koszul complex on $Y$ identifies the truncated sum with $-[\mathcal O_Y]$. For $r=3$, the terms of weight at most two give $[\Phi_1(\mathcal K(3))]=-[\mathcal O_Y(3)]+4[\mathcal O_Y(2)]-5[\mathcal O_Y(1)]$. Their difference gives \eqref{orlov-class}. Its Chern character is $e^{3H}-4e^{2H}+5e^H-1=1-H^2$ modulo $H^4$.

Write $V_+=\Phi_1(\mathcal E_+)$. The sum in \eqref{koszul-window-formula} gives $[V_+]=-[V]-2[\mathcal O_Y]$. For $r=1$ it gives $-[\mathcal O_Y(1)]$. For $r=4$ the four weight-three triples of weight-one coordinates cancel the four weight-three pairs with the weight-two coordinate. The remaining terms are those for $r=3$ tensored by $\mathcal O_Y(1)$. Consequently $[\Phi_1(\mathcal E(1))]=[V\otimes\mathcal O_Y(1)]$ and $[\Phi_1(\mathcal E_+(1))]=[V_+\otimes\mathcal O_Y(1)]$.

For the Gamma class with Chern roots divided by $2\pi i$ \cite[eq.~(2.13)]{chuang-2026-4da34a62}, the weighted Euler and normal sequences give
\begin{equation*}
  \widehat\Gamma_Y
  =\frac{\Gamma\mleft(1+\frac{2H}{2\pi i}\mright)\Gamma\mleft(1+\frac{H}{2\pi i}\mright)^4}{\Gamma\mleft(1+\frac{6H}{2\pi i}\mright)}
  =1+\frac7{12}H^2+\frac{68\zeta(3)}{(2\pi i)^3}H^3.
\end{equation*}
The Gamma class of \cite[Definition~2.17]{chiodo-2014-77e8bad8} is $(2\pi i)^{\deg_0/2}\widehat\Gamma_Y$. Applying the degree factor to the product gives
\begin{equation}\label{gw-framed-vector}
  v_V=\frac{(2\pi i)^{\deg_0/2}\mleft(\widehat\Gamma_Y\operatorname{ch}(V)\mright)}{(2\pi i)^3}
  =\frac{1+\frac53\pi^2H^2+68\zeta(3)H^3}{(2\pi i)^3}.
\end{equation}

With $(v,z,p)$ of \cite[p.~178]{chiodo-2014-77e8bad8} written as $(z,\hbar,H)$, the untwisted non-equivariant $I$-function is
\begin{equation*}
  I_Y(z,\hbar)=\hbar e^{H\log z/\hbar}\sum_{d=0}^\infty z^d\frac{\prod_{j=1}^{6d}(6H+j\hbar)}{\prod_{j=1}^{2d}(2H+j\hbar)\prod_{j=1}^d(H+j\hbar)^4}.
\end{equation*}
Put $x=11664z$ and let $(c)_n$ be the rising factorial. For the series $W(\rho,z)$ of \cite[Lemma~4.38]{chuang-2026-4da34a62} we write
\begin{equation}\label{frobenius-series}
  \Phi(\rho,z)=z^\rho\sum_{n=0}^\infty\frac{\prod_{\beta\in\mathcal A}(\beta+\rho)_n}{(1+\rho)_n^4}x^n,
  \qquad
  w_j(z)=[\rho^j]\Phi(\rho,z),
  \quad 0\leq j\leq3.
\end{equation}
Expanding the $I$-function in powers of $H/\hbar$ gives
\begin{equation}\label{i-function-periods}
  \frac{I_Y}{\hbar}=\sum_{j=0}^3(H/\hbar)^jw_j.
\end{equation}
Under $a=6\psi$, the map $Y_a\dashrightarrow X_a$ uses the degree-$108$ quotient of \cite[Section~4.1]{chuang-2026-4da34a62}, with $Y_a=\widetilde X_\psi$ and $X_a=X_\psi$ in that family.

On the quotient torus take $t_0=u^3/m$ and $t_i=x_i^6/m$ for $1\leq i\leq4$. In the orientation of \cite[eq.~(4.6)]{chuang-2026-4da34a62}, the residue and the form normalized at the maximal unipotent monodromy (MUM) point are
\begin{equation}\label{fermat-residue-forms}
  \Omega_X(a)=\Res\frac{\bigwedge_{j=0}^3\dd t_j/t_j}{\sum_{i=0}^4t_i-a},
  \qquad
  \Omega_{\mathrm{MUM}}=-a\Omega_X(a).
\end{equation}
The residue extends to the resolved family at $a=0$, where $\Omega_X(0)=\Omega_6$ of \cite[Section~4.1]{chuang-2026-4da34a62}.

With $\theta_x=x\dd/\dd x=z\dd/\dd z$, the $w_j$ satisfy the equation of \cite[eq.~(4.35)]{chuang-2026-4da34a62}
\begin{equation}\label{picard-fuchs}
  \mleft(\theta_x^4-x\prod_{\beta\in\mathcal A}(\theta_x+\beta)\mright)w=0.
\end{equation}
On $\Phi(\rho,z)$ the operator gives $\rho^4z^\rho$. The coefficients through $\rho^3$ therefore solve the homogeneous equation. Their span is the space of periods of $\Omega_{\mathrm{MUM}}/(2\pi i)^3$ in \eqref{fermat-residue-forms} \cite[eqs.~(4.6), (4.37)]{chuang-2026-4da34a62}. Since $\Omega_{\mathrm{MUM}}=-a\Omega_X(a)$ and $x=11664a^{-6}$, the equation for the residue periods on the punctured branch is obtained by applying the operator in \eqref{picard-fuchs} to $a$ times the period.

Put $t=w_1/(2\pi i w_0)$ \cite[Definition~2.11]{chuang-2026-4da34a62}. For the fundamental solution $\mathsf L_Y$, the genus-zero unit and adjoint identities apply to the ambient cup-product pairing \cite[Proposition~2.7]{chiodo-2014-77e8bad8}. The divisor coordinate is $2\pi itH$, and the unit pairing is
\begin{equation*}
  \mathscr Z_V^{\mathrm{GW}}(t)
  =\int_Y\mathsf L_Y(2\pi itH,1)v_V
  =\int_Y\frac{J_Y(2\pi itH,-1)}{-1}\cup v_V.
\end{equation*}
For $Y$ the mirror theorem gives $J_Y(2\pi itH,\hbar)=I_Y(z,\hbar)/w_0$ \cite[proof of Theorem~5.12]{chiodo-2014-77e8bad8}. Denote the corresponding pairings for $U=V,V_+$ by $\mathscr Z_U^{\mathrm{GW}}$ and put $\mathcal Q_U(z)=w_0(z)\mathscr Z_U^{\mathrm{GW}}(t(z))$. Substituting \eqref{i-function-periods} and \eqref{gw-framed-vector} yields
\begin{equation}\label{unnormalized-charge-period}
  \begin{split}
    \mathcal Q_V(z)
    &=3[H^3]\mleft(v_V\sum_{j=0}^3(-1)^jH^jw_j\mright)\\
    &=\frac{204\zeta(3)w_0-5\pi^2w_1-3w_3}{(2\pi i)^3}.
  \end{split}
\end{equation}

In the Frobenius basis $p_j=w_j/(2\pi i)^j$, the marked period column $(\mathcal F_0,\mathcal F_1,z^0,z^1)^T$ has entries \cite[eqs.~(2.10), (4.1)]{chuang-2026-4da34a62}
\begin{equation}\label{ct-period-coordinates}
  z^0=p_0,\qquad z^1=p_1,\qquad
  \mathcal F_0=-\frac{204\zeta(3)}{(2\pi i)^3}p_0+\frac74p_1+3p_3,\qquad
  \mathcal F_1=\frac74p_0-\frac12p_1-3p_2.
\end{equation}
The superscripts on $z^0$ and $z^1$ index the entries of the marked period column. In this basis \eqref{unnormalized-charge-period} becomes $\mathcal Q_V=-\mathcal F_0+3z^1$.

The same Gamma framing assigns $\mathcal O_Y$ the unnormalized period $-\mathcal F_0$, by \eqref{gw-framed-vector} with $\operatorname{ch}(V)$ replaced by $1$. Thus the unnormalized period of the complementary charge is
\begin{equation}\label{complementary-marked-period}
  \begin{split}
    \mathcal Q_{V_+}(z)&=3(\mathcal F_0-z^1)\\
    &=\frac{-612\zeta(3)w_0-9\pi^2w_1+9w_3}{(2\pi i)^3}.
  \end{split}
\end{equation}

\subsection{Continuation to the Fermat point}

For $U=V,V_+$, \eqref{unnormalized-charge-period} and \eqref{complementary-marked-period} give
\begin{equation*}
  (2\pi i)^3\mathcal Q_U(z)=
  \left.\mleft(-68\mu\zeta(3)+\lambda\pi^2\partial_\rho+\frac{\mu}{6}\partial_\rho^3\mright)
  \Phi(\rho,z)\right|_{\rho=0},
\end{equation*}
where $(\lambda,\mu)=(-5,-3)$ for $V$ and $(-9,9)$ for $V_+$. We use $v=1/x=a^6/11664$ in \eqref{A0-definition} with $\sigma=-a$.

Along \eqref{continuation-branch}, for $R$ large, the expansion through order three in $\rho$ is
\begin{equation*}
  \Phi(\rho,-R+i0)=e^{\pi i\rho}\sum_{\beta\in\mathcal A}R^{-\beta}K_\beta(\rho)U_\beta\mleft(-\frac{1}{11664R}\mright)+O(\rho^4),
\end{equation*}
The remainder is an analytic germ divisible by $\rho^4$. The products defining $K_\beta$ range over $\delta\in\mathcal A\setminus\{\beta\}$.
\begin{equation}\label{barnes-coefficient}
  K_\beta(\rho)=11664^{-\beta-\rho}\frac{\Gamma(1+\rho)^4\Gamma(1-\beta-\rho)\prod_{\delta\ne\beta}\Gamma(\delta-\beta)}{\Gamma(1-\beta)^4\prod_{\delta\ne\beta}\Gamma(\delta+\rho)}.
\end{equation}
Put $M(\rho)=\Gamma(1+\rho)^4\Gamma(1+2\rho)/\Gamma(1+6\rho)$. Then
\begin{equation}\label{barnes-sine-factor}
  K_\beta(\rho)=K_\beta(0)M(\rho)\frac{\sin(\pi\beta)}{\sin(\pi(\beta+\rho))}.
\end{equation}

After factoring out $z^\rho$, the series in \eqref{frobenius-series} is ${}_5F_4$ with upper parameters $1,(\beta+\rho)_{\beta\in\mathcal A}$ and four lower parameters $1+\rho$. Apply the connection formula \cite[eqs.~(16.8.7)--(16.8.8)]{dlmf-2010-fa11482d} for $\abs*{x}>1$ and $\abs*{\arg(-x)}<\pi$. For $\abs*{\rho}<1/12$ the upper-parameter differences are nonintegral and the lower parameters avoid poles. The four terms indexed by $\beta+\rho$ have an upper parameter $\beta+\rho$ equal to the lower parameter from $1$, leaving the four copies of $\beta$ in $U_\beta(1/x)$. Their leading coefficients are \eqref{barnes-coefficient} after $z^\rho(-x)^{-\beta-\rho}=e^{\pi i\rho}11664^{-\beta-\rho}R^{-\beta}$ on the chosen ray. The term indexed by $1$ has coefficient
\[
  \frac{\Gamma(1+\rho)^4\prod_{\beta\in\mathcal A}\Gamma(\beta+\rho-1)}
  {\Gamma(\rho)^4\prod_{\beta\in\mathcal A}\Gamma(\beta+\rho)}
  =\frac{\rho^4}{\prod_{\beta\in\mathcal A}(\beta+\rho-1)}.
\]
Its factor $z^\rho(-x)^{-1}$ and its hypergeometric factor at $1/x$, with upper parameters $1,1-\rho,1-\rho,1-\rho,1-\rho$ and lower parameters $(2-\beta-\rho)_{\beta\in\mathcal A}$, are holomorphic in $\rho$ there. Hence this term is divisible by $\rho^4$.

The Gamma multiplication formula gives
\begin{equation*}
  \prod_{\delta\in\mathcal A}\Gamma(\delta+\rho)=\frac{4\pi^2}{\sqrt3}11664^{-\rho}\frac{\Gamma(1+6\rho)}{\Gamma(1+2\rho)}.
\end{equation*}
Combining this identity with reflection and dividing by the value at $\rho=0$ proves \eqref{barnes-sine-factor}.

The derivatives of $M$ at zero are
\begin{equation*}
  M(0)=1,
  \qquad M'(0)=0,
  \qquad M''(0)=-\frac{14\pi^2}{3},
  \qquad M'''(0)=408\zeta(3).
\end{equation*}
Put $h_\beta(\rho)=e^{\pi i\rho}\sin(\pi\beta)/\sin(\pi(\beta+\rho))$. Differentiation gives $h_\beta'(0)=-\pi(\cot(\pi\beta)-i)$ and $h_\beta'''(0)=-2\pi^3(\cot(\pi\beta)-i)(3\cot^2(\pi\beta)+1)$. In the numerator of the continued period, the $\zeta(3)$ terms cancel because $\mu M'''(0)/6=68\mu\zeta(3)$. By \eqref{barnes-sine-factor} the coefficient of $R^{-\beta}U_\beta(v)$ is
\begin{equation}\label{filter-factorization}
  \begin{aligned}
    &\left.\mleft(-68\mu\zeta(3)+\lambda\pi^2\partial_\rho+\frac{\mu}{6}\partial_\rho^3\mright)
    \mleft(e^{\pi i\rho}K_\beta(\rho)\mright)\right|_{\rho=0}\\
    &=K_\beta(0)\left((\lambda-7\mu/3)\pi^2h_\beta'(0)
    +\frac{\mu}{6}h_\beta'''(0)\right)\\
    &=-\pi^3 K_\beta(0)(\cot(\pi\beta)-i)\bigl(\lambda+\mu(\cot^2(\pi\beta)-2)\bigr).
  \end{aligned}
\end{equation}
For $V$ the last parenthesis is $1-3\cot^2(\pi\beta)$, leaving $\beta=1/6,5/6$. For $V_+$ it is $9(\cot^2(\pi\beta)-3)$, leaving $\beta=1/3,2/3$. Reflection, recursion and multiplication in \eqref{barnes-coefficient} give
\begin{equation}\label{extreme-barnes-constants}
  \begin{gathered}
    K_{1/6}(0)=\frac{\sqrt3\,\widehat\Gamma_5}{96\pi^4},
    \qquad K_{5/6}(0)=-\frac{\sqrt3\,\widehat\Gamma_1}{3456\pi^4},\\
    K_{1/3}(0)=-\frac{3\widehat\Gamma_4}{32\pi^4},
    \qquad K_{2/3}(0)=\frac{\widehat\Gamma_2}{192\pi^4}.
  \end{gathered}
\end{equation}

\begin{theorem}
  On the branch \eqref{continuation-branch}, the continued periods agree with the FJRW pairings as analytic germs at $a=0$ after rescaling.
  \begin{align}
    \mathcal Q_V(a^{-6})&=-aA_0(-a)\mathscr Z_{\mathcal E}(s(a)),\label{exact-charge-flat-section}\\
    \mathcal Q_{V_+}(a^{-6})&=-aA_0(-a)\mathscr Z_{\mathcal E_+}(s(a)).\label{complementary-charge-continuation}
  \end{align}
\end{theorem}

\begin{proof}
  On the chosen branch $R^{-\beta}=e^{\pi i\beta}a^{6\beta}$. In \eqref{filter-factorization}, multiplication by $e^{\pi i\beta}/(2\pi i)^3$ gives $2iK_\beta(0)$ on the two branches for $V$ and $2i\sqrt3 K_\beta(0)$ on those for $V_+$. Using \eqref{extreme-barnes-constants} and then \eqref{potential-coefficients}, \eqref{component-hypergeometric}, and \eqref{complementary-unit-pairing}, we obtain
  \begin{align*}
    \mathcal Q_V(a^{-6})
    &=2i\bigl(aK_{1/6}(0)U_{1/6}(v)+a^5K_{5/6}(0)U_{5/6}(v)\bigr)\\
    &=\frac{i\sqrt3\,a}{3(2\pi i)^4}
    \bigl(\widehat\Gamma_5 A_0(-a)+\widehat\Gamma_1 A_3(-a)\bigr)\\
    &=-aA_0(-a)\mathscr Z_{\mathcal E}(s(a)),\\
    \mathcal Q_{V_+}(a^{-6})
    &=2i\sqrt3\bigl(a^2K_{1/3}(0)U_{1/3}(v)+a^4K_{2/3}(0)U_{2/3}(v)\bigr)\\
    &=\frac{3i\sqrt3\,a}{(2\pi i)^4}\bigl(\widehat\Gamma_4 A_1(-a)+\widehat\Gamma_2 A_2(-a)\bigr)\\
    &=-aA_0(-a)\mathscr Z_{\mathcal E_+}(s(a)).
  \end{align*}
  The continued expressions agree on the ray and the series on the right extend to $a=0$.
\end{proof}

By \cite[Proposition~3.20]{chuang-2026-4da34a62}, passage to either line-bundle twist computed in \eqref{koszul-window-formula} applies inverse large-radius monodromy to the marked period. On the Frobenius generating series this multiplies by $e^{-2\pi i\rho}$, replacing $h_\beta$ by $e^{-\pi i\rho}\sin(\pi\beta)/\sin(\pi(\beta+\rho))$. Its first and third derivatives have $i$ replaced by $-i$, so \eqref{filter-factorization} gives the multiplier
\begin{equation}\label{twisted-branch-multiplier}
  \frac{\cot(\pi\beta)+i}{\cot(\pi\beta)-i}=e^{2\pi i\beta}
\end{equation}
on both pairs of surviving branches.

Since $A_0(0)=1$ and $s(0)=0$, dividing \eqref{exact-charge-flat-section} by $a$ and taking the limit gives, by \eqref{component-origin},
\begin{equation}\label{main-critical-limit}
  -\frac{\pi^3i}{27}\lim_{\gamma_1, a\to0}\frac{\mathcal Q_V(a^{-6})}{a}
  =\frac{\pi^3i}{27}\mathscr Z_{\mathcal E}(0)
  =L(f_{\mathsf{108.4.a.c}},3).
\end{equation}

The $\beta=1/6$ term of $\Phi(0,z)$ and \eqref{extreme-barnes-constants} give
\begin{equation*}
  \lim_{\gamma_1, a\to0}\frac{w_0(a^{-6})}{a}
  =e^{\pi i/6}K_{1/6}(0)
  =\frac{27e^{\pi i/6}}{2\pi^3}L(f_{\mathsf{108.4.a.c}},3).
\end{equation*}
Taking the ratio of \eqref{main-critical-limit} in the form $\mathcal Q_V/a\to27iL(f_{\mathsf{108.4.a.c}},3)/\pi^3$ and this limit gives $\mathscr Z_V^{\mathrm{GW}}\to2\zeta_6$.

The principal period $w_0(-R+i0)$ is positive on $\gamma_1$ by \cite[Lemma~4.38]{chuang-2026-4da34a62}. On this branch the mirror coordinate and its exponential approach
\begin{equation*}
  t_*=\frac12+i\frac{L(f_{\mathsf{108.4.a.c}},\chi_{-4},3)}{L(f_{\mathsf{108.4.a.c}},3)}=\zeta_6,\qquad
  e^{2\pi it_*}=-e^{-\pi\sqrt3}
\end{equation*}
by \cite[eqs.~(4.43) and~(4.52)]{chuang-2026-4da34a62}. Here $\chi_{-4}$ is the quadratic character modulo four. These are values of the continued Gromov--Witten coordinates at the same Fermat point where the local FJRW coordinate vanishes.

For the genus-zero instanton series $\mathcal I(t)=(2\pi i)^{-3}\sum_{d\geq1}N_d^{\mathrm{GW}}e^{2\pi idt}$, the invariants are the rational virtual degrees grouped by $\int_\beta H=d$ as in \cite[Definition~2.11]{chuang-2026-4da34a62}. The prepotential $F^{(0)}$ in that normalization has instanton term $-\mathcal I$. Dividing the marked period column by $z^0$ and using its classical constants gives
\begin{equation*}
  \begin{split}
    \mathscr Z_V^{\mathrm{GW}}(t)
    &=3t-2F^{(0)}(t)+t(F^{(0)})'(t)\\
    &=\frac{204\zeta(3)}{(2\pi i)^3}+\frac54t-\frac12t^3
    +2\mathcal I(t)-t\mathcal I'(t).
  \end{split}
\end{equation*}
The identity $(2\pi i)^2\mathcal I'(t(z))=3(w_2/w_0-(w_1/w_0)^2/2)$ has limit $-\pi^2$ by \cite[eq.~(4.36) and Section~4.4]{chuang-2026-4da34a62}. Using $\mathscr Z_V^{\mathrm{GW}}\to2\zeta_6$ and $\zeta_6^3=-1$ in the preceding display gives the endpoint values of the analytically continued germs along $\gamma_1$
\begin{align*}
  \mathcal I'(t_*)&=\frac{-\pi^2}{(2\pi i)^2}=\frac14,\\
  2(2\pi i)^3\mathcal I(t_*)&=(2\pi i)^3\mleft(\zeta_6-\frac{1}{2}\mright)-204\zeta(3)
  =4\sqrt3\,\pi^3-204\zeta(3).
\end{align*}

\section{The compact comparison at the Fermat fiber}\label{compact-fermat-comparison}

\subsection{Integral transfer to the quotient}\label{fermat-integral-transfer}

Let $\pi_a\colon Y_a\dashrightarrow X_a$ be the quotient map near the Fermat fiber. The Laurent family is nondegenerate and $h^{2,1}(X_0)=1$ by \cite[Section~4.1]{chuang-2026-4da34a62}. At $a=0$ we construct the integral comparison map
\[
  \Psi_{\mathrm B}\colon H_5(\mathbb C^5,\{\rmRe W\geq1\};\mathbb Z)
  \longrightarrow H_3(X_0,\mathbb Z)
\]
by weighted projectivization of the relative boundary, the inverse tube map, and pushforward along the quotient graph.

Let $M=W^{-1}(1)\subset\mathbb C^5$ be the Milnor fiber. Let $E=(u/3)\partial_u+\sum_i(x_i/6)\partial_{x_i}$. Then $E(W)=W$ and $\omega_5$ has weight one. A logarithm on the half-plane $\rmRe W\geq1$ gives a weighted product trivialization with fiber $M$. The boundary map of the relative pair therefore identifies the relative group integrally with $H_4(M,\mathbb Z)$. For a relative class $\Gamma'$ let $C'$ denote its image. For $\Gamma_{\mathcal E}$ the cycle is the slice of the product-ray differences at $W=1$. The cancellation of finite ray faces makes that slice closed. The weighted cone on a compact cycle representing $C'$ over $0\leq r\leq1$ represents $\Gamma'$ in ordinary relative homology. Extending the cone to $r=\infty$ gives the rapid-decay chain for the period. Orient the radial parametrization $(r,y)\mapsto (r^{1/3}y_0,r^{1/6}y_1,\ldots,r^{1/6}y_4)$ by $r$ followed by $C'$. It gives, for a homogeneous polynomial $b$ of nonnegative integer weight $j$,
\begin{equation}\label{radial-fermat-integral}
  \int_{\Gamma'}e^{-W}b\omega_5
  =\int_0^\infty e^{-r}r^j\dd r\int_{C'} b\iota_E\omega_5
  =j!\int_{C'} b\iota_E\omega_5.
\end{equation}
The restricted holomorphic top form on $M$ is closed, so this value depends only on the class of $C'$.

Write $P^\circ$ for the weighted projective space with its point $[1:0:0:0:0]$ removed and $U^\circ=P^\circ\setminus Y$. The projection to the $x$-coordinates makes $P^\circ$ the total space of $\mathcal O_{\mathbb P^3}(2)$. In particular $H_5(P^\circ,\mathbb Z)=0$ and $H_4(P^\circ,\mathbb Z)=\mathbb Z$. Remove the three points on the $u$-axis from $M$ to get $M^\circ$. They have real codimension eight, so excision gives $H_4(M^\circ,\mathbb Z)\simeq H_4(M,\mathbb Z)$. Weighted projectivization is a six-sheeted covering $M^\circ\to U^\circ$. We use $C'$ also for its unique preimage under the excision isomorphism $H_4(M^\circ,\mathbb Z)\to H_4(M,\mathbb Z)$.

The integral Thom isomorphism gives the exact sequence
\begin{equation*}
  0\longrightarrow H_3(Y,\mathbb Z)
  \longrightarrow H_4(U^\circ,\mathbb Z)
  \longrightarrow H_4(P^\circ,\mathbb Z)
  \longrightarrow H_2(Y,\mathbb Z).
\end{equation*}
A class in $H_3(Y,\mathbb Z)$ maps to its tube, oriented by the positive normal circle followed by the cycle. The last map intersects a generator, a plane in the zero section $u=0$, with $Y$. Taking the coordinate plane $x_4=0$ gives a smooth plane sextic whose pairing with $H$ is $6$. Thus the last map is injective and the pushforward of $C'$ by weighted projectivization has a unique tube inverse $\widetilde\delta$ in $H_3(Y,\mathbb Z)$. The forms $\beta_j=b_j\iota_E\omega_5/W^{j+1}$ descend to $U^\circ$ by horizontality and weight zero. Their pullbacks to $M^\circ$ have denominator $1$. With the tube orientation above, applying the cohomological residue to \eqref{radial-fermat-integral} gives
\begin{equation}\label{tube-fermat-period}
  \int_{\Gamma'}e^{-W}b_j\omega_5
  =2\pi ij!\int_{\widetilde\delta}\Res_Y\beta_j .
\end{equation}

Resolve the graph at the Fermat fiber by $Y\xleftarrow{r_0}Z_0\xrightarrow{\widetilde\pi_0}X_0$. The induced map on integral homology is $(\pi_0)_*=(\widetilde\pi_0)_*\operatorname{PD}_{Z_0}^{-1}r_0^*\operatorname{PD}_Y$. Define $\Psi_{\mathrm B}(\Gamma')=(\pi_0)_*\widetilde\delta$. The relative boundary, lift and tube maps are natural for diagonal rotations. A diagonal symmetry of $W$ acts on the quotient torus by multiplying each $t_i$ by the inverse determinant. This translation extends on the fixed toric resolution. Equivariance on the dense tori extends to the closed graph, whose cycle determines its action.

\subsection{The residue comparison}

For the pullback of the residue at $a$ use a fiberwise graph resolution $Y_a\xleftarrow{r_a}Z_a\xrightarrow{\widetilde\pi_a}X_a$, with transpose-graph action $\pi_a^*=(r_a)_*\widetilde\pi_a^*$.

Use the quotient coordinates of \eqref{fermat-residue-forms}. On $x_4=1$, the exponent matrix from $(u,x_1,x_2,x_3)$ to $(t_0,\ldots,t_3)$ is $\operatorname{diag}(3,6,6,6)$ minus the all-ones matrix. Its signed determinant is $3\cdot6^3(1-1/3-3/6)=108$. Since $\sum_i t_i-a=(W-am)/m$, on this chart the ambient torus map gives
\begin{equation*}
  (t_0,\ldots,t_3)^*\frac{\bigwedge_{i=0}^3\dd t_i/t_i}{\sum_i t_i-a}
  =108\frac{\dd u\wedge\dd x_1\wedge\dd x_2\wedge\dd x_3}{W-am}.
\end{equation*}
On this chart $\iota_E\omega_5=\frac16\dd u\wedge\dd x_1\wedge\dd x_2\wedge\dd x_3$. Taking residues gives
\begin{equation}\label{fermat-residue-pullback}
  \pi_a^*\Omega_X(a)=648\Res_{Y_a}\frac{\iota_E\omega_5}{W-am}.
\end{equation}
On the graph resolution the two regular holomorphic forms agree by the calculation on the dense open set. Pushing down to $Y_a$ gives \eqref{fermat-residue-pullback}.

On the quotient torus $g$ is translation by $\zeta_6^{-1}$ in each $t_i$. Translation extends to the toric ambient variety of the fixed resolution and induces $g_a\colon X_a\to X_{\zeta_6^{-1}a}$. The logarithmic numerator is invariant and the denominator scales by $\zeta_6^{-1}$, so
\begin{equation}\label{fermat-residue-rotation}
  g_a^*\Omega_X(\zeta_6^{-1}a)=\zeta_6\Omega_X(a).
\end{equation}

Put $H_{\mathrm{exp}}=H^5(\Omega^\bullet_{\mathbb A^5/\mathbb Q},\dd-\dd W\wedge)^{\SL_W}$ and write $\nabla_a$ for Gauss--Manin differentiation along $a$. The compact classes are
\begin{equation*}
  \Xi_0=\Omega_6,\qquad
  \Xi_1=(\nabla_a\Omega_X)_0,\qquad
  \Xi_2=\frac{3}{2}(\nabla_a^3\Omega_X)_0,\qquad
  \Xi_3=\frac{1}{4}(\nabla_a^4\Omega_X)_0.
\end{equation*}

\begin{proposition}
  The classes $[b_j\omega_5]$ form a basis of $H_{\mathrm{exp}}$. The isomorphism
  \begin{equation*}
    H_{\mathrm{exp}}\xrightarrow{\sim} H^3_{\mathrm{dR}}(X_0/\mathbb Q),
    \qquad [b_j\omega_5]\longmapsto \frac{j!}{648}\Xi_j
  \end{equation*}
  satisfies
  \begin{equation}\label{fermat-period-compatibility}
    \int_{\Gamma'}e^{-W}b_j\omega_5
    =2\pi i\int_{\Psi_{\mathrm B}(\Gamma')}\frac{j!}{648}\Xi_j
  \end{equation}
  for every rapid-decay class $\Gamma'$.
\end{proposition}

\begin{proof}
  The invariant basis comes from the monomial bases of the one-variable twisted complexes. For each variable of exponent $d$, the top cohomology of the one-variable twisted complex has monomial representatives of degrees $0,\ldots,d-2$. The twisted differential raises the degree of each nonzero polynomial coefficient by $d-1$, since multiplication by the derivative of the potential determines its leading term. Leading-degree reduction gives the representatives. The tensor product of the five complexes and the invariant-character calculation in \zcref{fermat-invariant-basis} give the basis.

  To differentiate in $a$, choose one smooth projective fan refining the cover fan, the pullback of the quotient fan, and the normal fan of the pulled-back Newton polytope. The nondegeneracy of the quotient Laurent family survives pullback by the torus isogeny. After division by its supporting monomial the equation on each orbit is the corresponding face polynomial. Its derivatives along the orbit give smoothness of the strict transforms over the small disc. This gives a smooth projective family of graph resolutions $Y_a\xleftarrow{r_a}Z_a\xrightarrow{\widetilde\pi_a}X_a$. The cohomological graph action $(\pi_a)_*=(\widetilde\pi_a)_*r_a^*$ and its transpose $\pi_a^*$ commute with the Gauss--Manin connection.

  The residue of a relative form commutes with Gauss--Manin differentiation. The $k$th derivative in \eqref{fermat-residue-pullback} inserts $k!m^k$ and increases the pole order to $k+1$. The cases $k=0,1$ give the residues of $\beta_0,\beta_1$. For $j=2,3$ the form $\iota_{ub_j\partial_u}\omega_5/W^{j+1}$ has Euler weight zero, so the derivative in Cartan's formula is basic on $U^\circ$. In this case it is
  \begin{equation*}
    \dd\left(\frac{\iota_E\iota_{ub_j\partial_u}\omega_5}{W^{j+1}}\right)
    =\left(\frac{(j+1)ub_j\partial_u W}{W^{j+2}}
    -\frac{\partial_u(ub_j)}{W^{j+1}}\right)\iota_E\omega_5 .
  \end{equation*}
  The polynomial identities used here and below are
  \begin{align}
    \partial_u(ub_2)&=b_2, & ub_2\partial_u W&=3m^3,\notag\\
    \partial_u(ub_3)&=2b_3, & ub_3\partial_u W&=3m^4.\label{fermat-pole-derivatives}
  \end{align}
  Therefore
  \begin{align*}
    \Res_Y\beta_2&=9\Res_Y\frac{m^3\iota_E\omega_5}{W^4},\\
    \Res_Y\beta_3&=6\Res_Y\frac{m^4\iota_E\omega_5}{W^5}.
  \end{align*}
  The factors $(3/2)3!=9$ and $(1/4)4!=6$ in the derivatives give $\pi_0^*\Xi_j=648\Res_Y\beta_j$ for all $j$. The tube calculation \eqref{tube-fermat-period} and the definition of $\Psi_{\mathrm B}$ now give \eqref{fermat-period-compatibility}.

  For the relative class represented by $C$, the ray formula in \zcref{mirror-oscillatory-period} has nonzero Gamma and phase factors in each sector, so each residue and each $\Xi_j$ is nonzero. Differentiating \eqref{fermat-residue-rotation} gives $g^*\Xi_j=\zeta_6^{k_j}\Xi_j$. The distinct eigenvalues and $\dim H^3(X_0,\mathbb C)=4$ give a basis. The classes are rational in de Rham cohomology, hence give a basis over $\mathbb Q$ as well.
\end{proof}

The line of $\Xi_0$ is $H^{3,0}$. Transversality puts $\Xi_1$ in $F^2$, where its distinct eigenvalue forces its line to be $H^{2,1}$. Conjugation in Betti cohomology identifies the lines of $\Xi_2,\Xi_3$ with $H^{1,2}$ and $H^{0,3}$. The cover residues have the corresponding types by the pullback formula.

On the relative graph resolution the equality of regular forms used in \eqref{fermat-residue-pullback} and $\deg \widetilde\pi_a=108$ give $(\pi_a)_*\pi_a^*\Omega_X(a)=(\widetilde\pi_a)_*\widetilde\pi_a^*\Omega_X(a)=108\Omega_X(a)$. Since the graph actions commute with differentiation, this gives
\begin{equation}\label{fermat-graph-trace}
  (\pi_0)_*\pi_0^*\Xi_j=108\Xi_j,\qquad 0\leq j\leq3 .
\end{equation}

In ordered Tate coordinates the de Rham generator $\omega_f$ of \cite[Section~2.2]{chuang-2026-4da34a62} is
\[
  \omega_{\mathsf{108.4.a.c}}=f_{\mathsf{108.4.a.c}}(q)
  \frac{\dd q}{q}\wedge\frac{\dd u_1}{u_1}\wedge\frac{\dd u_2}{u_2}.
\]
The comparison $\Phi_6\colon M_{f_{\mathsf{108.4.a.c}}}\to(X_0,p_X,0)$ sends this generator to $\Xi_0$ and multiplies the normalized modular cup pairing by $6$ \cite[Theorem~4.29 and eqs.~(4.30), (4.33)]{chuang-2026-4da34a62}.

\begin{proposition}
  The correspondence $(\pi_0^*\circ p_X\circ(\pi_0)_*)/108$ defines a summand of the homological motive of $Y$ over $\mathbb Q$. The graph identifies this summand with $(X_0,p_X,0)$. The map $\pi_0^*\Phi_6/648$ sends $\omega_{\mathsf{108.4.a.c}}$ to $\Res_Y\beta_0$.
\end{proposition}

\begin{proof}
  \zcref{fermat-graph-trace} gives $(\pi_0)_*\pi_0^*=108\id$ on the span of $\Xi_0$ and $\Xi_3$. Since $p_X$ vanishes in every other degree by \cite[Theorem~4.29]{chuang-2026-4da34a62}, we have $(\pi_0)_*\pi_0^*p_X=108p_X$ in the category of motives modulo homological equivalence. This makes the cover correspondence idempotent and gives $\pi_0^*/108$, restricted by the projectors, as inverse to the graph on the two summands. \zcref{fermat-residue-pullback} gives the asserted image of $\omega_{\mathsf{108.4.a.c}}$.
\end{proof}

Over $\mathbb Q$ the isomorphism with the fixed modular motive identifies the full $\ell$-adic representations, including inertia and the bad-prime Euler factors.

\subsection{Comparison of the marked cycles}

Use the rational Gamma marking of the ambient numerical $K$-group on the branch \eqref{continuation-branch} \cite[Section~4.3 and Proposition~3.20]{chuang-2026-4da34a62}. The marked period for $\mathcal O_Y$ is $-\mathcal F_0$, equal to its unnormalized unit pairing. Twisting by $\mathcal O_Y(-1)$ gives positive large-radius monodromy, since $\log z\mapsto\log z+2\pi i$ multiplies $I_Y(z,-1)$ by $e^{-2\pi iH}$, the factor from the twist after Gamma framing. The twists of $\mathcal O_Y$ give agreement on the line-bundle basis. The periods \eqref{ct-period-coordinates} are taken against $\Omega_{\mathrm{MUM}}/(2\pi i)^3$. For an ambient numerical class $U$, write $\delta_U(a)\in H_3(X_a,\mathbb Q)$ for its marked cycle on the branch. Parallel transport gives the endpoint $\delta_U=\delta_U(0)$.

\begin{theorem}\label{fermat-compact-cycle}
  For $(\Gamma,U)=(\Gamma_{\mathcal E},V)$ or $(\Gamma_+,V_+)$ and $r=0,1$, the compact comparison in $H_3(X_0,\mathbb Q)$ is
  \[
    \Psi_{\mathrm B}(g_*^r\Gamma)=-\delta_{U\otimes\mathcal O_Y(r)}.
  \]
\end{theorem}

\begin{proof}
  By \eqref{fermat-residue-forms}, \eqref{exact-charge-flat-section}, \eqref{complementary-charge-continuation}, and \eqref{complementary-period-comparison}, the unrotated periods satisfy
  \begin{equation}\label{marked-oscillatory-germ}
    \int_{\delta_U(a)}\Omega_X(a)
    =-\frac{(2\pi i)^3}{a}\mathcal Q_U(a^{-6})
    =-\frac{648}{2\pi i}\int_{\Gamma}e^{-W+am}\omega_5 .
  \end{equation}
  These integrals extend to $a=0$. On the rays the substitution by $g$ gives
  \[
    \int_{g_*\Gamma}e^{-W+am}\omega_5
    =\zeta_6\int_\Gamma e^{-W+\zeta_6am}\omega_5 .
  \]
  In the residue period this multiplies the branch $a^{6\beta-1}U_\beta(a^6/11664)$ by $e^{2\pi i\beta}$. By \eqref{twisted-branch-multiplier}, \eqref{marked-oscillatory-germ} thus holds with the corresponding rotation and twist.

  The decay estimate on the ray chains allows differentiation under the integral. Integration in $u$ of $\partial_u(e^{-W}ub_j)$ using \eqref{fermat-pole-derivatives} gives
  \[
    \int_{g_*^r\Gamma}e^{-W}m^3\omega_5
    =\frac13\int_{g_*^r\Gamma}e^{-W}b_2\omega_5,
    \qquad
    \int_{g_*^r\Gamma}e^{-W}m^4\omega_5
    =\frac23\int_{g_*^r\Gamma}e^{-W}b_3\omega_5 .
  \]
  The finite boundary terms cancel between rays, and the terms at infinity vanish. For $j=0,1$ use $b_0=1$, $b_1=m$. For $j=2,3$ apply the factors $3/2$ and $1/4$ in the definition of $\Xi_j$. In all four cases \eqref{marked-oscillatory-germ} and \eqref{fermat-period-compatibility} give
  \[
    \int_{\delta_{U\otimes\mathcal O_Y(r)}}\Xi_j
    =-\frac{648}{2\pi i\,j!}\int_{g_*^r\Gamma}e^{-W}b_j\omega_5
    =-\int_{\Psi_{\mathrm B}(g_*^r\Gamma)}\Xi_j.
  \]
  The residue basis separates the rational homology classes, proving the claim.
\end{proof}

Let $P_{\mathrm B}=\mathbb Q\delta_V+\mathbb Qg_*\delta_V$ be the Betti homology plane of the difference, with orthogonal complement for the intersection pairing. By equivariance $P_{\mathrm B}$ lies in the negative eigenspace of $\iota_*$ and the pair $(\delta_{V_+},g_*\delta_{V_+})$ lies in the positive eigenspace. Each pair is independent by the two nonzero moment columns in \eqref{koszul-ray-moments} with distinct rotation multipliers. Thus the two spans are $P_{\mathrm B}$ and $P_{\mathrm B}^\perp$. Under Poincar\'e duality $P_{\mathrm B}$ corresponds to $H^{\mathrm{att}}_{X_0}$ of \cite[Theorem~4.29]{chuang-2026-4da34a62}.

\begin{proposition}\label{fermat-betti-projector}
  On the branch \eqref{continuation-branch}, the map induced by $\Phi_1$ on the rational span of the Koszul classes, followed by the Gamma marking and Poincar\'e duality, carries $p_-$ of \eqref{categorical-projector} to the action of $p_X$ on $H^3(X_0,\mathbb Q)$.
\end{proposition}

\begin{proof}
  The images of $\mathcal K(r)$ for $0\leq r\leq3$ in \eqref{koszul-window-formula} are triangular in the line-bundle basis with diagonal entries $-1$. The two shifted differences and the two shifted sums give the two eigenspaces of the categorical shift by three. By \zcref{fermat-compact-cycle} and the Hodge types of the four $\Xi_j$, their marked Poincar\'e duals span the two Hodge planes of $H^3$. On these planes $p_-$ acts by $1$ and $0$, respectively. The algebraic modular projector $p_X$ has the same action by \cite[Theorem~4.29 and Proposition~4.41]{chuang-2026-4da34a62}.
\end{proof}

The marked periods of $V$ and $V_+$ are $-\mathcal F_0+3z^1$ and $3(\mathcal F_0-z^1)$ by \eqref{ct-period-coordinates} and \eqref{complementary-marked-period}. Inverse monodromy sends $p_j$ to $\sum_{k=0}^j(-1)^kp_{j-k}/k!$. Applying it to the two periods in \eqref{ct-period-coordinates} gives the rows of the two twists. Since the marked periods form a basis of solutions of \eqref{picard-fuchs}, the rows for $(\delta_V,g_*\delta_V,\delta_{V_+},g_*\delta_{V_+})$ in the marked period column are
\[
  \begin{pmatrix}
    -1&0&0&3\\
    -1&-1&1&1\\
    3&0&0&-3\\
    3&3&-9&3
  \end{pmatrix}.
\]
The cup matrix in the marking of \cite[Proposition~3.20]{chuang-2026-4da34a62} is $J_4=\left(
  \begin{smallmatrix}0&I_2\\-I_2&0
\end{smallmatrix}\right)$. With $\int_\delta\alpha=\int_{X_0}\alpha\cup\operatorname{PD}(\delta)$, the Poincar\'e dual of a row $r$ has column $-J_4r^T$. The intersection matrix of these rows is
\[
  \begin{pmatrix}2J_2&0\\0&-18J_2
  \end{pmatrix},
  \qquad
  J_2=
  \begin{pmatrix}0&1\\-1&0
  \end{pmatrix}.
\]
This gives the negatives of the corresponding categorical Euler pairings.

In the normalization of \cite[eq.~(4.49) and Corollary~4.50]{chuang-2026-4da34a62}, the period column of $\Omega_6$ is $-54L(f_{\mathsf{108.4.a.c}},3)(c_1+i\sqrt3c_2)$, where $c_1=(2,-1,1,2)^T$ and $c_2=(0,-3,-1,0)^T$ are the columns of the matrix in \cite[eq.~(4.34)]{chuang-2026-4da34a62}. The first two marked rows give
\begin{align}
  \int_{\delta_V}\Omega_6&=-216L(f_{\mathsf{108.4.a.c}},3),\label{marked-fermat-period}\\
  \int_{g_*\delta_V}\Omega_6&=\zeta_6\int_{\delta_V}\Omega_6.\label{ratio-marked-fermat-cycles}
\end{align}

The anti-invariant cycles have zero periods against $\Xi_1$ and $\Xi_2$. For the marked cycle $\delta_V$, \zcref{fermat-compact-cycle} and \eqref{fermat-period-compatibility} give
\begin{equation*}
  \int_{\delta_V}\Xi_3
  =-\frac{648}{2\pi i\cdot3!}\int_{\Gamma_{\mathcal E}}e^{-W}b_3\omega_5
  =\frac{\sqrt3}{36\pi}\widehat\Gamma_1
  =\frac{\sqrt3\,\pi^3}{1458L(f_{\mathsf{108.4.a.c}},3)}.
\end{equation*}
The holomorphic entry is \eqref{marked-fermat-period}. Rotation gives the period matrix for rows $(\delta_V,g_*\delta_V)$ and columns $(\Xi_0,\Xi_3)$,
\begin{equation*}
  \begin{pmatrix}
    -216L(f_{\mathsf{108.4.a.c}},3) & \dfrac{\sqrt3\,\pi^3}{1458L(f_{\mathsf{108.4.a.c}},3)}\\[6pt]
    -216\zeta_6 L(f_{\mathsf{108.4.a.c}},3) & \dfrac{\sqrt3\,\pi^3\zeta_6^{-1}}{1458L(f_{\mathsf{108.4.a.c}},3)}
  \end{pmatrix}.
\end{equation*}
Since $\zeta_6^{-1}-\zeta_6=-i\sqrt3$, its determinant is $4i\pi^3/9=-(2\pi i)^3/18$.

\subsection{Integral lattices in compact homology}

By \zcref{fermat-compact-cycle} the four marked cycles lift to integral classes. Let $\Lambda_X=H_3(X_0,\mathbb Z)/\mathrm{tors}$, viewed in rational homology, and let $L_-=\mathbb Z\delta_V+\mathbb Zg_*\delta_V$.

\begin{proposition}\label{saturated-fermat-lattice}
  One has $L_-=\Lambda_X\cap P_{\mathrm B}$ and $\delta_V\cdot g_*\delta_V=2$.
\end{proposition}

\begin{proof}
  The marked intersection calculation gives $\delta_V\cdot g_*\delta_V=2$. On $P_{\mathrm B}$ the eigenvalues $\zeta_6,\zeta_6^{-1}$ give $g_*^2-g_*+1=0$. Its action on the ordered basis is
  \begin{equation*}
    g_*(\delta_V,g_*\delta_V)=(\delta_V,g_*\delta_V)
    \begin{pmatrix}0&-1\\1&1
    \end{pmatrix}.
  \end{equation*}
  Put $L_-^{\mathrm{sat}}=\Lambda_X\cap P_{\mathrm B}$. The intersection determinant of $L_-^{\mathrm{sat}}$ times $[L_-^{\mathrm{sat}}:L_-]^2$ is $4$. The index is therefore $1$ or $2$. Index $2$ would give an invariant line $2L_-^{\mathrm{sat}}/2L_-$ in $L_-/2L_-$. The displayed matrix has irreducible characteristic polynomial $x^2+x+1$ over $\mathbb F_2$, so the index is $1$.
\end{proof}

Both generators are primitive in $\Lambda_X$. In the rational cohomology marking the lattice is $\mathbb Zc_2+\mathbb Z(c_2-c_1)/2$, in which $\mathbb Zc_1+\mathbb Zc_2$ has index $2$.

Unimodularity of $\Lambda_X$ and primitivity of $L_-$ make restriction $\lambda\mapsto (\lambda\cdot -)|_{L_-}$ onto $\Hom(L_-,\mathbb Z)$, with kernel $\Lambda_X\cap P_{\mathrm B}^\perp$. The pairing identifies the image of $L_-$ with twice this dual group. Hence $\Lambda_X/(L_-\oplus(\Lambda_X\cap P_{\mathrm B}^\perp))\simeq(\mathbb Z/2\mathbb Z)^2$. The orthogonal projector onto $P_{\mathrm B}$ carries $\Lambda_X$ onto $\frac12 L_-$, the elements of $P_{\mathrm B}$ pairing integrally with $L_-$. Its denominator on $\Lambda_X$ is exactly $2$.

\begin{corollary}\label{complementary-saturation}
  The saturated lattice $L_+=\Lambda_X\cap P_{\mathrm B}^\perp$ has ordered basis $(\delta_{V_+}/3,(g_*\delta_{V_+})/3)$ with intersection pairing $-2$.
\end{corollary}

\begin{proof}
  The marked intersection calculation gives $-18$ on $(\delta_{V_+},g_*\delta_{V_+})$. The quotient $\Lambda_X/(L_-\oplus L_+)$ above has order four. Unimodularity and the intersection determinant $4$ of $L_-$ give determinant $4$ for $L_+$, so the marked span has index nine in $L_+$.

  The eigenvalues $\zeta_6^2$ and $\zeta_6^4$ of $g^*$ on the dual cohomology plane give $g_*^2+g_*+1=0$ on $L_+$. The marked span is generated by $\delta_{V_+}$ and $g_*\delta_{V_+}$, so the relation makes it stable under $g_*$. It therefore holds on the quotient by this span. If this quotient were cyclic of order nine, $g_*$ would act by multiplication by an integer $r$ satisfying $r^2+r+1\equiv0\bmod 9$. Reduction modulo three gives $r\equiv1\bmod 3$, which yields $r^2+r+1\equiv3\bmod 9$. The quotient is therefore killed by three. Since $3L_+$ has index nine, it equals the marked span. Dividing the marked basis by three gives the stated basis and intersection pairing.
\end{proof}

Write $v_0=\delta_V$ and $v_1=g_*\delta_V$ for the basis of $L_-$, and put $u_0=\delta_{V_+}/3$ and $u_1=(g_*\delta_{V_+})/3$ for the basis of $L_+$. Put $\zeta_3=\zeta_6^2$. By \eqref{fermat-period-compatibility}, the two nonzero moments on $\Gamma_+$ in \eqref{koszul-ray-moments} give the first row of the period matrix for $(u_0,u_1)$ against $(\Xi_1,\Xi_2)$. The eigenvalues of $g^*$ give the second row.
\begin{equation*}
  P_X=
  \begin{pmatrix}
    1&1\\
    \zeta_3&\zeta_3^2
  \end{pmatrix}
  \operatorname{diag}\mleft(6\sqrt3\pi L(f_{\mathsf{27.2.a.a}},1),
  -\frac{2\pi^2}{27L(f_{\mathsf{27.2.a.a}},1)}\mright).
\end{equation*}

Since $\Gamma_{\mathcal E}+\Gamma_+=2C$, the two compact comparisons give $-\Psi_{\mathrm B}(C)=(v_0+3u_0)/2$ and $-\Psi_{\mathrm B}(g_*C)=(v_1+3u_1)/2$ in free homology. Subtracting $u_i$ gives the gluing classes $d_i=(v_i+u_i)/2$, for $i=0,1$. In the marked period coordinates their rows are $(0,0,0,1)$ and $(0,0,-1,1)$. Their projections to $\bigl((1/2)L_-\bigr)/L_-$ are independent, so they generate $\Lambda_X/(L_-\oplus L_+)$.

\subsection{The Fermat cubic correspondence}

We use the projective Fermat cubic $F_3$ of \cite[Section~2.4]{li-2018-d24e9fb6} and the cubic threefold $T$
\begin{equation*}
  T=\setc*{[Z_0:\cdots:Z_4]\in\mathbb P^4}{\sum_{i=0}^4 Z_i^3=0},
  \qquad
  F_3=\{A^3+B^3+C^3=0\}\subset\mathbb P^2.
\end{equation*}
Squaring the weight-one coordinates gives a finite morphism $r\colon Y\to T$, $[u:x_1:\cdots:x_4]\mapsto[u:x_1^2:\cdots:x_4^2]$. It has degree $8$ by the $16$ square-root choices modulo simultaneous sign on the dense torus. The section $T\cap\{Z_0+Z_1=0\}$ is the cone over $F_3$ with vertex $p=[1:-1:0:0:0]$. Blow up $p$ by $b\colon\widetilde T\to T$. The strict transform $\widetilde S$ is a $\mathbb P^1$-bundle $q\colon\widetilde S\to F_3$ whose rulings are $[s:-s:tA:tB:tC]$. Write $j\colon\widetilde S\hookrightarrow\widetilde T$ for the inclusion and use $o=[1:-1:0]$ to form the degree-one projector $\pi_1^{F_3}=\Delta_{F_3}-[o\times F_3]-[F_3\times o]$. Define the cylinder correspondence and its transfer to $X_0$ by
\begin{equation*}
  \mathcal C=b_*j_*q^*\pi_1^{F_3},\qquad
  \Gamma_{\mathrm{alg}}=(\pi_0)_*r^*\mathcal C\colon h^1(F_3)(-1)\longrightarrow h(X_0).
\end{equation*}

In the chart $Z_0=1$ set $v=Z_1+1$. The local equation is $3v-3v^2+v^3+\sum_{i=2}^4 Z_i^3=0$, so the cone has multiplicity $3$ at $p$. If $H$ is the hyperplane class on $T$ and $E_{\mathrm{exc}}$ the exceptional divisor, the strict transform has class $b^*H-3E_{\mathrm{exc}}$. Both divisors have degree $1$ on a ruling. The blowup at a point preserves $H^3$, so the self-intersection formula for $j$ and integration along $q$ give ${}^t\mathcal C\,\mathcal C=-2\id$.

On $F_3$ take $\eta_E=\Res_{F_3}(\Omega_E/G_E)$ and $\eta'_E=\Res_{F_3}(ABC\,\Omega_E/G_E^2)$, where $G_E=A^3+B^3+C^3$ and $\Omega_E$ is the homogeneous volume form. In the chart $C=-1$ they are represented by $\dd x/(3y^2)$ and $x\,\dd x/(9y^4)$ with the normal differential first. Put $F_T=\sum_i Z_i^3$. The two residue classes on $T$ whose pullbacks to $Y$ are $\SL_W$-invariant are
\begin{equation*}
  \theta=\Res_T\frac{Z_0\Omega_T}{F_T^2},\qquad
  \theta'=\Res_T\frac{Z_1Z_2Z_3Z_4\Omega_T}{F_T^3},
\end{equation*}
where $\Omega_T$ is the homogeneous volume form. On $x_4=Z_4=1$, the Jacobian of $r$ has factor $8x_1x_2x_3$. The weighted Euler contraction in $\beta_1,\beta_2$ has factor $1/6$. Thus $r^*(\theta,\theta')=48(\Res_Y\beta_1,\Res_Y\beta_2)$, so
\begin{equation}\label{sextic-cylinder-residue-pullback}
  \pi_0^*(\Xi_1,\Xi_2)=\frac{27}{2}r^*(\theta,\theta').
\end{equation}

The cylinder is equivariant for the diagonal action on the last three coordinates. In the Jacobian-ring description of $H^{2,1}(T)$ the five linear numerators have exponent tuples with one entry $2$ and four entries $1$. The character of $\eta_E$ on the last three coordinates has exponents $(1,1,1)$, so $\mathcal C\eta_E$ belongs to the span of $\theta$ and $\theta_1=\Res_T(Z_1\Omega_T/F_T^2)$. Interchanging $Z_0,Z_1$ fixes the base of the ruling and sends $\theta$ to $-\theta_1$, hence $\mathcal C\eta_E$ is a multiple of $\theta-\theta_1$.

We compute the cylinder transpose on $\theta$. The ruling in the chart $C=-1$ is $[s:-s:tx:ty:-t]$. For $s\ne0$, put $\lambda=t/s$. On the ruling in the chart $Z_0=1$ we have $Z_1=-1$ and $(Z_2,Z_3,Z_4)=(\lambda x,\lambda y,-\lambda)$. Write $(F_T)_i=\partial F_T/\partial Z_i$. Where $BC\ne0$, the Jacobian opens $(F_T)_1\ne0$ and $(F_T)_3\ne0$ cover each ruling. The first contains $\lambda=0$ and the second contains $\lambda=\infty$. The pole-lowering primitives are
\begin{equation*}
  \kappa_i=-\frac{Z_0\,\iota_{\partial_{Z_i}}\Omega_T}{(F_T)_iF_T},\qquad i=1,3.
\end{equation*}
The forms $Z_0\Omega_T/F_T^2-\dd\kappa_i$ have simple poles on these opens \cite[Section~3(b)]{carlson-1980-3aa2527b}. On the overlap in the chart $Z_0=1$, the two normal contractions give $c=-(\dd Z_2\wedge\dd Z_4)/((F_T)_1(F_T)_3)$.

In this order the opens give $\delta\kappa=\kappa_3-\kappa_1$. For the total differential $D=\dd+(-1)^p\delta$ on forms of degree $p$, subtracting $D\kappa$ adds $\delta\kappa$ on the overlap. The contraction identity $\kappa_3-\kappa_1=(\dd F_T/F_T)\wedge c$ thus gives residue $c$ with the normal differential first. The simple-pole residues on the individual opens vanish on the ruling surface by degree. The pullback along the ruling is
\begin{equation*}
  c|_{\widetilde S}
  =-\frac{\dd(\lambda x)\wedge\dd(-\lambda)}{9\lambda^2y^2}
  =-\frac{1}{3}\frac{\dd\lambda}{\lambda}\wedge\eta_E .
\end{equation*}
For an overlap two-form with this order of differentials, the normalized fiber trace integrates along the positively oriented boundary of the disk about $\lambda=0$ and divides by $2\pi i$. Indeed, if smooth local two-forms $h_1,h_3$ have difference $h_3-h_1=c|_{\widetilde S}$, subtracting $Dh$ leaves $-\dd h_i$ on each open. Stokes' formula on the two hemispheres gives the boundary integrand $h_3-h_1$. Since $\oint\dd\lambda/\lambda=2\pi i$, we obtain ${}^t\mathcal C\theta=-\eta_E/3$ on $BC\ne0$ and hence on $F_3$. Coordinate interchange gives ${}^t\mathcal C\theta_1=\eta_E/3$. Applying ${}^t\mathcal C$ to the multiple of $\theta-\theta_1$ and using ${}^t\mathcal C\,\mathcal C=-2\id$ gives $\mathcal C\eta_E=3(\theta-\theta_1)$.

Under $r^*$ the characters of $\theta,\theta_1$ have exponents $(2,2,2,2,2)$ and $(1,4,2,2,2)$ in $\mu_3\times\mu_6^4$. The former is trivial on $\SL_W$, while the latter is nontrivial there. Since $(\pi_0)_*$ is $\SL_W$-invariant, it kills $r^*\theta_1$ and its conjugate. On the surviving line, \eqref{sextic-cylinder-residue-pullback} and the degree-$108$ graph trace \eqref{fermat-graph-trace} give
\begin{equation*}
  (\pi_0)_*r^*\theta
  =\frac{2}{27}(\pi_0)_*\pi_0^*\Xi_1=8\Xi_1,\qquad
  (\Gamma_{\mathrm{alg}})_{\mathrm{dR}}(\eta_E)=24\Xi_1 .
\end{equation*}
Put $\Phi_+=\Gamma_{\mathrm{alg}}/24$. Its de Rham image in degree three is the positive eigenspace of $\iota^*$, since it contains the line of $\Xi_1$ and its complex conjugate and the source has rank two. Under Betti comparison this eigenspace is Poincar\'e dual to $P_{\mathrm B}^\perp$.

\subsection{Realizations of the complementary motive}\label{sextic-complementary-normalization}

Orient the real oval $c_0^E$ positively for $\eta_E$ and set $c_1^E=(\tau_3)_*c_0^E$ for the order-three rotation $\tau_3(x,y)=(\zeta_3 x,y)$. The cycles have distinct points at infinity and meet in the affine chart only at $(0,1)$, since $x\in\mathbb R\cap\zeta_3\mathbb R$. Their oriented tangents in $x$ are $1,\zeta_3$, so $c_0^E\cdot c_1^E=1$ and they form an integral symplectic basis. The arc $(0,1)\to(1,0)$ and its two cyclic permutations cover the oval with this orientation. The permutations preserve $\eta_E$, so the Fermat cubic integral gives $\int_{c_0^E}\eta_E=3L(f_{\mathsf{27.2.a.a}},1)$.

At a point $y=0$ with $x=\alpha$, $\alpha^3=1$, the local coordinate $y$ gives $\eta_E=-\dd y/(3x^2)$ and $\eta'_E=-\dd y/(9xy^2)$. Since $x=\alpha+O(y^3)$, the latter has a double pole with zero residue. In the chart $u=1/x$, $v=y/x$ at infinity, the forms are $-\dd u/(3v^2)$ and $-u\,\dd u/(9v^4)$, so both are regular there. With a local primitive $F=-y/(3\alpha^2)+O(y^4)$ of $\eta_E$, one has $\Res(F\eta'_E)=1/27$ at each of the three poles. Since the residues vanish, integrating $\eta'_E$ on representatives avoiding the poles defines periods on $H_1(F_3,\mathbb Z)$.

The pullbacks of $\eta_E,\eta'_E$ by $\tau_3$ are $\zeta_3\eta_E,\zeta_3^2\eta'_E$, respectively. The bilinear relation for the oriented basis gives
\[
  3L(f_{\mathsf{27.2.a.a}},1)(\zeta_3^2-\zeta_3)\int_{c_0^E}\eta'_E
  =2\pi i\sum_{y=0}\Res(F\eta'_E)=\frac{2\pi i}{9}.
\]
Consequently the period matrix in the indicated bases is
\begin{equation*}
  P_E=
  \begin{pmatrix}
    1&1\\
    \zeta_3&\zeta_3^2
  \end{pmatrix}
  \operatorname{diag}\mleft(3L(f_{\mathsf{27.2.a.a}},1),
  -\frac{2\pi}{27\sqrt3 L(f_{\mathsf{27.2.a.a}},1)}\mright).
\end{equation*}

Let $N$ be the matrix of the dual Betti map $P_{\mathrm B}^\perp\to H_1(F_3,\mathbb Q)$ in the bases $(u_0,u_1)$ and $(c_0^E,c_1^E)$. The Tate convention is $\int_\delta(\Phi_+)_{\mathrm{dR}}(\alpha)=2\pi i\int_{(\Phi_+)_{\mathrm B}^{\vee}\delta}\alpha$. Comparing the holomorphic columns and cancelling $6\pi i L(f_{\mathsf{27.2.a.a}},1)\ne0$ gives
\begin{equation*}
  N^T(1,\zeta_3)^T=-i\sqrt3(1,\zeta_3)^T,\qquad
  N=
  \begin{pmatrix}-1&2\\-2&1
  \end{pmatrix}.
\end{equation*}
Indeed $1,\zeta_3$ are linearly independent over $\mathbb R$, so a real elliptic cycle is determined by its holomorphic period. Comparing the second columns gives
\begin{equation*}
  N^T(2\pi i P_E)=P_X
  \begin{pmatrix}1&0\\0&-2
  \end{pmatrix},\qquad
  (\Phi_+)_{\mathrm{dR}}(\eta'_E)=-2\Xi_2 .
\end{equation*}
\begin{proposition}\label{sextic-complementary-motive}
  In homological motives over $\mathbb Q$ with rational coefficients, the correspondence $p_+=-\Gamma_{\mathrm{alg}}\,{}^t\Gamma_{\mathrm{alg}}/864$ cuts out the summand with Betti realization Poincar\'e dual to $P_{\mathrm B}^{\perp}$. The map $\Gamma_{\mathrm{alg}}\colon h^1(F_3)(-1)\to(X_0,p_+,0)$ is an isomorphism with inverse $-{}^t\Gamma_{\mathrm{alg}}/864$.
\end{proposition}

\begin{proof}
  The intersection matrices in the elliptic and compact bases are $J_2$ and $-2J_2$ by the oval intersection and \zcref{complementary-saturation}. The covariant Betti map $H_1(F_3,\mathbb Q)\to P_{\mathrm B}^\perp$ has matrix $N/2$ in these bases, since $(N/2)^T(-2J_2)=J_2N$. The composite ${}^t\Phi_+\,\Phi_+$ has matrix $N^2/2=-(3/2)I$. In homological motives this yields
  \begin{equation*}
    {}^t\Gamma_{\mathrm{alg}}\,\Gamma_{\mathrm{alg}}
    =24^2{}^t\Phi_+\,\Phi_+=-864\id,\qquad
    p_+=-\frac{2}{3}\Phi_+\,{}^t\Phi_+ .
  \end{equation*}
  Thus $-{}^t\Gamma_{\mathrm{alg}}/864$ composed with $\Gamma_{\mathrm{alg}}$ is the identity on $h^1(F_3)(-1)$, and the reverse composite is $p_+$. This makes $p_+$ idempotent with the asserted image in degree three. The source projector $\pi_1^{F_3}$ selects $h^1(F_3)$.
\end{proof}

\begin{corollary}\label{sextic-middle-motive}
  The middle motive of $X_0$ decomposes over $\mathbb Q$ as
  \begin{equation*}
    (X_0,p_X+p_+,0)\simeq M_{f_{\mathsf{108.4.a.c}}}\oplus h^1(F_3)(-1).
  \end{equation*}
\end{corollary}

\begin{proof}
  In degree three $p_X$ and $p_+$ act as orthogonal projections onto the two eigenspaces of $\iota^*$. Both act by zero in the other degrees. Thus they are orthogonal modulo homological equivalence and their sum acts as the degree-three projector. Combine \zcref{sextic-complementary-motive} with the isomorphism in \cite[Theorem~4.29]{chuang-2026-4da34a62}.
\end{proof}

\begin{remark}
  The four compact eigenperiods realize the Gross--Deligne period formula for the two summands of \zcref{sextic-middle-motive}. On the negative and positive eigenspaces of $\iota^*=g^{3*}$, let $\zeta_3$ act by $(g^*)^2$ and $g^*$, respectively. Each eigenspace then has dimension one over $\mathbb Q(\zeta_3)$. The two embeddings give the Hodge types $(3,0),(0,3)$ on the first and $(2,1),(1,2)$ on the second.

  For the embedding of type $(p,q)$, the conductor-three equations have exponents $2q-p$ at $1$ and $2p-q$ at $2$ when that embedding is taken first. The Gross--Deligne product is therefore $\Gamma(2/3)^{2q-p}\Gamma(1/3)^{2p-q}$ \cite[Section~4]{maillot-2004-79fdaf2a}.
  On the compact side, \eqref{koszul-ray-moments} and \eqref{fermat-period-compatibility} give a nonzero period of $\Xi_j$ proportional over $\overline{\mathbb Q}$ to $\widehat\Gamma_{6-k_j}/(2\pi i)$. Reflection and duplication give the following representatives for both calculations, modulo $\overline{\mathbb Q}^{\times}$ and in the order $\Xi_0,\Xi_1,\Xi_2,\Xi_3$
  \begin{equation*}
    \frac{\Gamma(1/3)^9}{\pi^3},\qquad
    \Gamma(1/3)^3,\qquad
    \frac{\pi^3}{\Gamma(1/3)^3},\qquad
    \frac{\pi^6}{\Gamma(1/3)^9}.
  \end{equation*}
\end{remark}

The curve $F_3$ is a model of the modular curve $X_0(27)$ over $\mathbb Q$ \cite[Section~2.4 and Remark~4.2]{li-2018-d24e9fb6}. Taking the uncompleted $L$-functions of the $\ell$-adic realizations and including the Tate twist gives
\begin{equation*}
  L(H^3(X_0),s)=L(f_{\mathsf{108.4.a.c}},s)L(f_{\mathsf{27.2.a.a}},s-1).
\end{equation*}
The two modular factors also occur in the analysis of the sextic orbifold point in \cite[following eq.~(5.83)]{blesse-2026-b8e6cc3a}.

\subsection{The integral image of rapid-decay homology}

\begin{lemma}\label{sextic-torsion-free}
  The group $H_3(X_0,\mathbb Z)$ is torsion-free.
\end{lemma}

\begin{proof}
  The quotient torus in \eqref{fermat-residue-forms} satisfies $t_0^2t_1t_2t_3t_4=1$. Let $e_0,\ldots,e_3$ be its character basis from $t_0,\ldots,t_3$, and let $n_0,\ldots,n_3$ be the dual basis. The Newton simplex and its polar are
  \begin{align*}
    \Delta&=\operatorname{conv}(e_0,e_1,e_2,e_3,-2e_0-e_1-e_2-e_3),\\
    \Delta^*&=\operatorname{conv}(n_*,n_*+3n_0,n_*+6n_1,n_*+6n_2,n_*+6n_3),
    \qquad n_*=-\sum_{i=0}^3 n_i.
  \end{align*}
  The proper face monomials are affinely independent. In the torus, the critical equations of $\sum_i t_i$ give $t_0=2t_4$ and $t_1=t_2=t_3=t_4$, where $\sum_i t_i=6t_4\ne0$. Thus the Fermat equation is nondegenerate. The lattice spanned by the points on the edges of $\Delta^*$ contains each $n_i$, since $n_*$ and $n_*+n_i$ belong to the same edge. The toric Brauer formula gives zero Brauer group for $X_0$. The identification with torsion in $H^3(X_0,\mathbb Z)$ and integral Poincar\'e duality give the result \cite[Corollaries~3.2 and~3.9]{batyrev-2006-5c79ebbc}.
  % Batyrev--Kreuzer locators checked in arXiv:math/0505432v1.
\end{proof}

Write $\mathsf H=H_5(\mathbb C^5,\{\rmRe W\ge1\};\mathbb Z)$. Use Pham's rotations $\omega_0$ on $u$ by $\zeta_3$ and $\omega_i$ on $x_i$ by $\zeta_6$, so $\omega_1=g$. We use $N_d(t)=1+t+\cdots+t^{d-1}$ and write $I_{\SL_W}$ for the augmentation ideal of $\mathbb Z[\SL_W]$. In the module computations we write a rotation for its pushforward. Use $q_-=t^2-t+1$ and $q_+=t^2+t+1$, so $q_-q_+=1+t^2+t^4$.

\begin{proposition}\label{sextic-integral-kernel}
  The compact cycle map fits into an exact sequence
  \begin{equation*}
    0\longrightarrow I_{\SL_W}\mathsf H
    \longrightarrow\mathsf H\xrightarrow{\Psi_{\mathrm B}}H_3(X_0,\mathbb Z)
    \longrightarrow(\mathbb Z/3\mathbb Z)^2\longrightarrow0 .
  \end{equation*}
  Its kernel has rank $1246$ and its image is $L_-+3\mathbb Z d_0+3\mathbb Z d_1$.
\end{proposition}

\begin{proof}
  The boundary isomorphism in \zcref{fermat-integral-transfer} identifies $\mathsf H$ with the reduced homology of the Milnor fiber. The boundary of the oriented ray product $C$ is the positive simplex acted on by the product of the coordinate differences. The mixed-exponent presentation of the Milnor fiber gives \cite[Part~I, Section~2, Theorem~1]{pham-1965-e5f838b5}
  \begin{equation}\label{sextic-milnor-module}
    \mathbb Z[\omega_0,\ldots,\omega_4]/(N_3(\omega_0),N_6(\omega_1),\ldots,N_6(\omega_4))\xrightarrow{\sim}\mathsf H,\qquad f\longmapsto fC .
  \end{equation}
  The powers of $\omega_0$ run from zero to one, and those of each $\omega_i$ from zero to four, so $\mathsf H$ has rank $1250$. By equivariance, $\Psi_{\mathrm B}$ factors through $\SL_W$-coinvariants. On these coinvariants $\omega_0$ acts as $g^2$ and each $\omega_i$ acts as $g$, since $\det\omega_0=\det g^2$ and $\det\omega_i=\det g$ for $i\geq1$. With $t$ denoting $g$ on the quotient, $N_6(t)=(1+t)N_3(t^2)$ gives
  \begin{equation}\label{sextic-rapid-decay-coinvariants}
    \mathsf H_{\SL_W}\simeq \mathcal R,\qquad \mathcal R=\mathbb Z[t]/(1+t^2+t^4).
  \end{equation}
  The image of $C$ corresponds to $1$. The sum of its $648$ translates under $\SL_W$ maps to $648\Psi_{\mathrm B}(C)$.

  The gluing classes and \zcref{sextic-torsion-free} give the integral basis $(v_0,v_1,d_0,d_1)$ of $H_3(X_0,\mathbb Z)$. The rotations on $v_i,u_i$ give
  \[
    gd_0=d_1,\qquad g^2d_0=v_1-d_0-d_1,\qquad g^3d_0=d_0-v_0.
  \]
  Thus $(d_0,gd_0,g^2d_0,g^3d_0)$ has determinant one in the given basis. Since $g^4d_0=d_1-v_1$, the map $f(t)\mapsto f(g)d_0$ identifies $\mathcal R$ with compact homology as a $\mathbb Z[t]$-module. The comparison $\Psi_{\mathrm B}(C)=v_0-3d_0$ now gives
  \[
    \mathcal R\longrightarrow \mathcal R,\qquad f\longmapsto -(2+t^3)f.
  \]
  In $\mathcal R$ one has $t^6=1$, so $(2+t^3)(2-t^3)=3$. The multiplier is injective since $\mathcal R$ is free over $\mathbb Z$. Its cokernel is the additive group of
  \[
    \mathcal R/(2+t^3)\mathcal R\simeq\mathbb F_3[t]/((t-1)^2).
  \]
  Indeed, in characteristic three the relation $t^3=1$ reduces $1+t^2+t^4$ to $1+t+t^2=(t-1)^2$, which divides $t^3-1$. In this quotient $v_0=(1-t^3)d_0$ and $v_1=tv_0$ vanish, while $d_0,d_1$ correspond to $1,t$. Thus the terminal map reduces the two $d_i$ coordinates modulo three, with Smith factors $1,1,3,3$. Its kernel is the stated image, and the kernel of $\Psi_{\mathrm B}$ is $I_{\SL_W}\mathsf H$ of rank $1250-4$.

  For a basis monomial $w$ of \eqref{sextic-milnor-module} outside $\{1,g,g^2,g^3\}$, reduce its image in \eqref{sextic-rapid-decay-coinvariants} to a remainder $r_w(t)$. The remainders of $t^j$ for $j=0,\ldots,5$ are $1,t,t^2,t^3,-1-t^2,-t-t^3$, and $t^6=1$. The differences $wC-r_w(g)C$ form a kernel basis using the distinct remaining monomials as pivots.
\end{proof}

The anti-invariant orbit has a nonzero relation after applying $\Psi_{\mathrm B}$. In \eqref{sextic-milnor-module},
\[
  (g^2-g+1)\Gamma_{\mathcal E}
  =(g^2-g+1)(1-g^3)C=2(1+g^2+g^4)C .
\]
The last polynomial is a nonzero normal form in the $g$-factor, and its image in \eqref{sextic-rapid-decay-coinvariants} vanishes. Over $\mathbb Q$, averaging identifies $\SL_W$-invariants with coinvariants. Since $g$ commutes with $\SL_W$, this nonzero kernel element shows that $\Gamma_{\mathcal E}$ has a non-invariant component. The two cycles $\Gamma_{\mathcal E},g\Gamma_{\mathcal E}$ map to a basis of $L_-$ up to sign, so their span is strictly smaller than the full $g$-orbit span.

\begin{proposition}
  On the eigensublattices $\mathsf H^-$ and $\mathsf H^+$ of $g^3$ the kernels of $\Psi_{\mathrm B}$ are $I_{\SL_W}\mathsf H^-$ and $I_{\SL_W}\mathsf H^+$ of ranks $748$ and $498$. The images are $L_-$ and $3L_+$, respectively.
\end{proposition}

\begin{proof}
  In the $g$-factor $\mathbb Z[t]/(q_+(1+t^3))$ of \eqref{sextic-milnor-module}, cancellation gives the negative eigensublattice $(q_+)$ with annihilator $(1+t^3)$. For the positive eigensublattice use $t^3-1=(t-1)q_+$. Since $1+t^3$ is monic and coprime to $t-1$ over $\mathbb Q$, it divides every positive eigenvector representative integrally. Thus the positive eigensublattice is $(1+t^3)$ with annihilator $(q_+)$. The remaining factors are free of rank $250$ together, giving ranks $750$ and $500$.

  Imposing $\omega_0=t^2$ and $\omega_i=t$ adds $q_-q_+$ and $N_6(t)$ to each annihilator. Since $1+t^3=(1+t)q_-$ and $(1+t)(-t)=1-q_+$, the resulting coinvariants and their inclusion-induced maps into $\mathcal R$ are
  \[
    \mathbb Z[t]/(q_-)\longrightarrow \mathcal R,\quad f\longmapsto q_+ f,
    \qquad
    \mathbb Z[t]/(q_+)\longrightarrow \mathcal R,\quad f\longmapsto (1+t^3)f .
  \]
  Cancellation in $\mathbb Z[t]$ and the invertibility of $1+t$ modulo $q_+$ give injectivity and images $q_+\mathcal R,q_-\mathcal R$, respectively. Cancellation against $t^3+1=(1+t)q_-$ and $t^3-1=(t-1)q_+$ identifies these with $\mathcal R^-,\mathcal R^+$. Here $\mathcal R^\pm$ are the eigensublattices for multiplication by $t^3$. The polynomial $q_-$ annihilates $\mathcal R^-$ and $q_+$ annihilates $\mathcal R^+$. The comparison multiplier acts on $\mathcal R^-,\mathcal R^+$ by $-1,-3$. In compact homology $q_+(g)d_0=v_1$ and $(1+g^3)d_0=u_0$, whose rotations complete bases of $L_-$ and $L_+$. The two kernels are the respective augmentation submodules, with ranks $750-2$ and $500-2$.
\end{proof}

\begin{proposition}
  The two eigensublattices determine the quotients
  \begin{equation*}
    \mathsf H/(\mathsf H^-\oplus\mathsf H^+)\simeq(\mathbb Z/2\mathbb Z)^{500},
    \qquad
    \ker\Psi_{\mathrm B}/(I_{\SL_W}\mathsf H^-\oplus I_{\SL_W}\mathsf H^+)
    \simeq(\mathbb Z/2\mathbb Z)^{498}.
  \end{equation*}
\end{proposition}

\begin{proof}
  In the $g$-factor, quotienting by both eigensublattices gives $\mathbb Z[t]/(q_+,1+t^3)\simeq\mathbb F_2[t]/(q_+)\simeq\mathbb F_4$, since $t^3=1$ modulo $q_+$. Tensoring with the remaining factors gives $\mathbb F_4^{250}$. On the coinvariants the quotient is likewise $\mathcal R/(\mathcal R^-+\mathcal R^+)=\mathcal R/(q_+,1+t^3)=\mathbb F_4$. The signed multiplier identifies this quotient with $\operatorname{im}\Psi_{\mathrm B}/(L_-\oplus3L_+)$.

  Write $K=\ker\Psi_{\mathrm B}$ and $K^\pm=I_{\SL_W}\mathsf H^\pm$. Since the two eigensublattice images have zero intersection, $K\cap(\mathsf H^-\oplus\mathsf H^+)=K^-\oplus K^+$. Hence the quotient map to coinvariants induces an exact sequence
  \[
    0\longrightarrow K/(K^-\oplus K^+)\longrightarrow
    \mathbb F_4^{250}\longrightarrow\mathbb F_4\longrightarrow0 .
  \]
  The last map evaluates $\omega_0$ at $t^2$ and each $\omega_i$ at $t$. It is $\mathbb F_4$-linear since $g$ acts by $t$, so its kernel has dimension $249$ over $\mathbb F_4$.
\end{proof}

\section*{Declarations}

\subsection*{Funding}
The authors were partially supported by Taiwan NSTC grant 115-2115-M-002-010-MY2 and NTU Core Consortiums grant 115L890503 (TIMS).

\subsection*{Author contributions}
Both authors contributed to and approved the manuscript.

\subsection*{Data availability}
This study generated and analysed no datasets.

\subsection*{Competing interests}
The authors have no relevant financial or non-financial interests to disclose.

\subsection*{Statement on AI use}
During the preparation of this manuscript, the authors benefited from the assistance of GPT-6. The original ideas, main results, and overall mathematical framework of this work were developed by the authors. All AI-assisted suggestions and outputs were evaluated by the authors, who take full responsibility for the correctness of the manuscript.

\printbibliography

\end{document}